\documentclass[11pt]{article}
\usepackage{eurosym}
\usepackage{amsmath,amssymb,amsthm,amsfonts}
\usepackage{bbm}
\usepackage{subcaption}
\usepackage{appendix}
\usepackage{mathrsfs}
\usepackage{multirow}
\usepackage{rotating}
\usepackage{xcolor}
\usepackage{lscape}
\usepackage{verbatim}
\usepackage{graphicx}
\usepackage{cancel}
\usepackage[normalem]{ulem}
\usepackage{url}
\usepackage{booktabs}
\usepackage{authblk}
\usepackage[normalem]{ulem}
\usepackage{nicematrix}

\definecolor{Alecolor}{rgb}{0,0.5,0.5}

\usepackage{algorithm}
\usepackage{algpseudocode}

\numberwithin{equation}{section} 

\newtheorem{theorem}{Theorem}[section]
\newtheorem{corollary}{Corollary}[section]
\newtheorem{lemma}{Lemma}[section]
\newtheorem{proposition}{Proposition}[section]
\newtheorem{definition}{Definition}[section]
\newtheorem{remark}{Remark}
\newtheorem{example}{Example}
\newtheorem*{Acknowledgments}{Acknowledgments}
\usepackage{tikz}

\def\XX{\boldsymbol{X}}
\def\xx{\boldsymbol{x}}

\def\GG{\boldsymbol{G}}
\def\II{\mathcal{IP}}
\def\cc{\boldsymbol{c}}
\def\gg{\boldsymbol{g}}
\def\rr{\boldsymbol{r}}
\def\ee{\boldsymbol{e}}

\def\RRR{\boldsymbol{R}}

\def\ww{\boldsymbol{w}}

\def\FFF{\mathcal{B}}

\def\yy{\boldsymbol{y}}

\def\mm{\boldsymbol{m}}
\def\pp{\boldsymbol{p}}

\def\RR{\mathbb{R}}
\def\aa{\boldsymbol{a}}

\def\zz{\boldsymbol{z}}
\def\hh{\boldsymbol{h}}
\def\QQ{\mathbb{Q}}
\def\ff{\boldsymbol{f}}

\def\design{\mathcal{X}}

\def\HHH{\mathcal{H}}
\def\BS{\mathcal{S}}
\def\BP{\mathcal{PB}}

\DeclareMathOperator{\rank}{rank}

\DeclareMathOperator{\supp}{supp}
\DeclareMathOperator{\rowspace}{rowspace}
\newcommand{\one}{\mathbf 1}

\def\vv{\boldsymbol{v}}
\def\duep{\boldsymbol{1}-2\boldsymbol{p}}

\begin{document}

\author{ R.~FONTANA\footnote{%
Corresponding author: Roberto Fontana,
Department of Mathematical Sciences G. Lagrange, Politecnico di
Torino. Email: roberto.fontana@polito.it}   \\ \textit{\ 
Department of Mathematical Sciences G. Lagrange,} \\ {Politecnico di
Torino.}
\\ P. SEMERARO\\ \textit{\ 
Department of Mathematical Sciences G. Lagrange,} \\ {Politecnico di
Torino.}}
\title{Fr\'echet classes of high-dimensional Bernoulli distributions}
\maketitle

\begin{abstract}
Generating Fr\'echet classes of high-dimensional Bernoulli distributions with given means is a challenging task that has only been partially solved. We propose a polynomial representation of the whole simplex of multivariate Bernoulli distributions and, by combining it with a geometrical approach, we analytically construct extreme points of each class of probability mass function with given means, even in high dimension. The extreme points have support on at most $d+1$ points, where $d$ is the dimension, and can be used to generate many probability mass functions in the class. We also show that the proposed algebraic representation encodes statistical properties: it provides a unique decomposition of any probability mass function into a palindromic  and a non-palindromic  component, and it characterizes the correlation structure.
\end{abstract}

\section{Introduction}

High-dimensional Bernoulli distributions play a central role in many fields. In finance, and specifically in credit risk \cite{ansari2026robust,fontana2021model}, Bernoulli variables represent default indicators, while in insurance \cite{bernard2014risk} they are indicators of risk events. In statistical mechanics, multivariate Bernoulli distributions are studied with a focus on negative dependence \cite{borcea2009negative,pemantle2000towards,branden2012negative}. In statistics, the properties and the dependence structure of classes of Bernoulli distributions have been widely investigated \cite{huber2019admissible,mutti2025symmetric,dai2013multivariate,cossette2013multivariate}, also in view of applications, for example to introduce and drive the dependence of classes of copulas \cite{blier-wong2022stochastic,blier2024new,cossette2025generalized}.
Since most of this literature focuses on modeling dependence, the main objects of interest are the Fr\'echet classes $\FFF_d(\pp)$ of $d$-dimensional Bernoulli distributions with given means $\pp=(p_i, i=1,\ldots, d)$.
Generating Fr\'echet classes $\FFF_d(\pp)$ is a challenging task that has only been partially solved. In \cite{fontana2018representation} the authors prove that the classes $\FFF_d(\pp)$ are convex polytopes and reduce this problem to the search for their extreme points. Extreme points are not only the building blocks of the class; they are also of interest in their own right. In fact, many functionals, such as moments and convex risk measures, attain their bounds at the extreme points \cite{fontana2021model}, and finding bounds for dependence and risk measures is an important task, for example, in insurance and finance; see\cite{bernard2014risk,bernard2017value}. Furthermore, they are useful for simulation and estimation \cite{fontana2023exchangeable}. Finally, they are easy to handle, since their support contains at most $d+1$ points in any dimension $d$.
For a given $\pp$, the extreme points can be computed in low dimension using for example the software 4ti2 \cite{4ti2}; in high dimension, however, this becomes computationally infeasible, since the number of extreme points grows rapidly with $d$: for example, for $d=6$ and $p_i=2/5$, $i=1,\ldots, d$, the class has $1,251,069$ extreme points.
The problem has been solved for the special case of exchangeable Bernoulli distributions with mean $p$ in \cite{fontana2021model}, and has been partially addressed with a novel algebraic approach for the special case of equal means in \cite{fontana2024high}. Building on this algebraic approach, this paper proposes a complete algebraic representation of the whole simplex $\FFF_d$ of Bernoulli distributions, by defining a map $\mathcal{H}$ from $\FFF_d$ to the polynomial ring $\mathbb{Q}[\zz]$, $\zz=(z_1, \ldots, z_{d-1})$.
By combining the new algebraic representation of probability mass functions through polynomials with the geometrical representation of probability mass functions as points in a polytope, we can analytically construct extreme points, and many probability mass functions, in any given class $\FFF_d(\pp)$, thus for arbitrary, possibly different, means $\pp$, even in high dimension. In particular, we provide a rank-based characterization of the extreme points  and, by combining the geometrical and algebraic approaches, an explicit construction of extreme points.

The algebraic approach allows us to study the statistical properties of $\FFF_d(\pp)$ for any $\pp\in (0,1)^d$. It provides an algebraic representation of the classes of symmetric and palindromic distributions \cite{marchetti2016palindromic}, and a unique decomposition of any probability mass function into a palindromic (or symmetric) component and a non-palindromic (or asymmetric) component. This has implications for the study of dependence measures, their bounds and their admissible ranges.
As a first step in this direction, we conclude the paper with a study of the correlation structure. Correlations and correlation ranges are a classical topic in the statistical literature \cite{rao2004efficiency,chaganty2006range,crowder1995use}. The range of admissible correlations for binary variables is well known in the bivariate case, while the multivariate case has been widely studied, see e.g.\ \cite{lachieze2015regularity} and references therein. In \cite{fontana2018representation} the authors prove that correlation bounds are attained at extreme points, but finding them in practice is still an open issue. We show that the correlation range of the probability mass functions associated with a given polynomial has a width that depends only on the polynomial, and that its structure is inherited from the cut polytope.

The paper is organized as follows. Section~\ref{sec:problem} formulates the problem and describes the geometrical structure of the classes $\FFF_d(\pp)$, $\pp\in(0,1)^d$. Section~\ref{sec:chextreme} provides a rank-based characterization of the extreme points of $\FFF_d(\pp)$ and its geometrical interpretation. Section~\ref{MainR} introduces the algebraic representation of $\FFF_d$ through the map $\mathcal{H}$, characterizes its kernel as the class of palindromic distributions and derives the unique decomposition of a probability mass function. These results, combined with the geometrical approach, are used in Section~\ref{sec:generation} to generate extreme points and probability mass functions in a given Fr\'echet class. Specifically, Section~\ref{sec:alg} develops the algebraic approach, Section~\ref{Sec:Comparison p} discusses the special case of equal means, Section~\ref{sec:geom} presents the complementary geometric approach, and Section~\ref{sec:walk} explores the set of extreme points by changing the basis of the quotient space. Finally, Section~\ref{sec:corr} studies the correlation structure of the probability mass functions associated with a given polynomial.

\section{Problem formulation}\label{sec:problem}
Let $\FFF_d$ be the simplex of $d$-dimensional Bernoulli probability mass functions (pmfs) and $\FFF_d(\pp)=\FFF_d(p_1,\ldots, p_d)$ the Fr\'echet class of $d$-dimensional Bernoulli pmfs with mean vector $\pp=(p_1,\ldots, p_d)^\top$, with the convention that, if $p_j=p$, $j=1,\ldots,d$, we write $\FFF_d(p)$.
Let $\XX=(X_1,\ldots,X_d)^\top$ be a multivariate Bernoulli random vector with pmf $f \in \FFF_d(\pp)$. We denote by $\ff = (f_1,\ldots, f_{2^d})^\top=(f({\xx}):\xx\in\design_d)$ the column vector containing the values of $f$ over $\design_d=\{0, 1\}^d$. We make the non-restrictive assumption that the set $\design_d$ of $2^d$ binary vectors is ordered according to the reverse-lexicographical criterion, i.e., with the first coordinate varying fastest. For example, $\design_3=\{000, 100, 010, 110, 001, 101, 011, 111\}$.

We assume that $\pp\in(0,1)^d$. The pmf $f\in \FFF_d(\pp)$ satisfies the following constraints:
\begin{equation} \label{eq:constraints}
E[X_i]=p_i, \qquad i=1,\ldots,d.
\end{equation}
Since $E[X_i]+E[1-X_i]=1$, these constraints can be equivalently written as
\[
(p_i-1)E[X_i]+p_i E[1-X_i]=0,
\qquad i=1,\ldots,d.
\]
Observing that
\[
E[X_i]=\sum_{\substack{\xx\in\design_d\\x_i=1}}f(\xx),
\qquad
E[1-X_i]=\sum_{\substack{\xx\in\design_d\\x_i=0}}f(\xx),
\]
we can express the constraints in matrix form as
\begin{equation} \label{eq:constraintsHp}
H_{\pp} \ff=\boldsymbol{0},
\end{equation}
where $\boldsymbol{0}$ denotes the $d\times 1$ zero vector and $H_{\pp}$ is the $d\times 2^d$ matrix defined as
\begin{equation} \label{eq:Hp}
H_{\pp}=
\begin{pmatrix}
p_1 & p_1-1 & p_1 & p_1-1 & \ldots & p_1 & p_1-1 \\
p_2 & p_2 & p_2-1 & p_2-1 & \ldots & p_2-1 & p_2-1 \\
\vdots & \vdots & \vdots & \vdots & & \vdots & \vdots \\
p_d & p_d & p_d & p_d & \ldots & p_d-1 & p_d-1
\end{pmatrix}.
\end{equation}
The $2^d$ columns of $H_{\pp}$ are the elements of the Cartesian product
$\{p_1,p_1-1\}\times\cdots\times\{p_d,p_d-1\}$.

The set of pmfs satisfying the homogeneous system \eqref{eq:constraintsHp} is the convex polytope
\begin{equation}\label{eq:polit}
\mathcal{C}(\pp)=\mathcal{C}_{\pp} \cap
\FFF_d,
\end{equation}
where $\FFF_d=\left\{
\ff\in\mathbb{R}^{2^d}:
\ff\geq 0,\;
\sum_{\xx\in\design_d}f(\xx)=1
\right\}$ is the simplex of Bernoulli pmfs and $\mathcal{C}_{\pp}$ is the polyhedral cone defined as
\[
\mathcal{C}_{\pp}=
\left\{
\ff\in\mathbb{R}^{2^d}:
H_{\pp}\ff=\boldsymbol{0},\;
\ff\geq 0
\right\}.
\]
Every nonzero ray of $\mathcal{C}_{\pp}$ meets the normalization hyperplane in exactly one pmf. It follows that $\FFF_d(\pp)=\mathcal{C}(\pp)$.
The pmfs in $\FFF_d(\pp)$, i.e., the normalized nonnegative solutions of the linear system $H_{\pp}\ff=\boldsymbol{0}$ in \eqref{eq:constraintsHp}, are convex combinations of the extreme points of the convex polytope $\FFF_d(\pp)$. Formally, for any $f\in \FFF_d(\pp)$
there exist $\lambda_1\geq0,\ldots, \lambda_n\geq0$ summing up to one and extreme points $\rr_1,\ldots,\rr_n\in \FFF_d(\pp)$ such that
\begin{equation*}
\ff=\sum_{i=1}^{n}\lambda_i\rr_i,
\end{equation*}
where the number of extreme points $n=n(\pp,d)$ depends on $\pp$ and $d$.
We call  $\rr_i=(r_i(\xx): \xx\in \design_d)$ extreme points or extreme pmfs of $\FFF_d(\pp)$. We denote by $\RRR_i$ a random vector with pmf $r_i$.
The size of the system \eqref{eq:constraintsHp} grows very fast because the number of unknowns is $2^d$, and finding all the extreme points becomes computationally infeasible. For example, for the moderate-size case $d=6$ and $p=\frac{2}{5}$ there are $1{,}251{,}069$ extreme pmfs. For the special case of equal means, \cite{fontana2024high} addressed this issue by introducing an algebraic representation of $\FFF_d(p)$. We use a similar approach and in Section \ref{MainR} we introduce an algebraic representation of $\FFF_d(\pp)$ for any $\pp$.
The algebraic representation is based on an equivalent formulation of the constraints in equations~\eqref{eq:constraints} and~\eqref{eq:constraintsHp}. Since $E[1-X_i]=1-p_i$, it follows that $E[1-X_i]-E[X_i]=1-2p_i$, $i=1,\ldots,d$. Therefore, the constraints can be expressed in matrix form as
\begin{equation} \label{eq:constraintsH}
H\ff=\vv,
\end{equation}
where $H=(h_{ij}: i=1,\ldots,d,\; j=1,\ldots,2^d)$ is the $d\times 2^d$ matrix defined as
\begin{equation} \label{eq:H}
H=
\begin{pmatrix}
  1 & -1 & 1 & -1 & \ldots & 1 & -1 \\
  1 &  1 & -1 & -1 & \ldots & -1 & -1 \\
  \vdots & \vdots & \vdots & \vdots & & \vdots & \vdots \\
  1 &  1 & 1 & 1 & \ldots & -1 & -1
\end{pmatrix},
\end{equation}
and $\vv=\duep$ is the $d\times 1$ column vector $(1-2p_1,\ldots,1-2p_d)^\top$. The $2^d$ columns of $H$ correspond to the $2^d$ vertices of the $d$-dimensional hypercube $\{-1,1\}^d$.
The point $\vv$ belongs to the interior of the cube $[-1,1]^d$, since
$-1< v_i< 1$, $i=1,\ldots,d$.
Since $f$ is a pmf, the equation $H\ff=\vv$ expresses
$\vv$ as a convex combination of the vertices of the cube. We have
\begin{equation}\label{eq:politH}
\FFF_d(\pp)=\mathcal{C}(\pp)=
\left\{
\ff\in\mathbb{R}^{2^d}:
\ff\geq 0,\;
H\ff=\vv,\;
\sum_{\xx\in\design_d}f(\xx)=1
\right\}.
\end{equation}
We observe that  $H_{\pp}=\frac12(H-\vv\one^\top)$ or, equivalently, $H=2H_{\pp}+\vv\one^\top$, where $\one$ denotes the $2^d$-dimensional column vector of ones.
We label the columns of $H$ using signed monomials in the variables $z_1,\ldots,z_{d-1}$.
Specifically, the label of the $j$-th column is defined as
\begin{equation}\label{eq:hpolentries}
h_j(\zz)=h_{dj}\prod_{i=1}^{d-1}
z_i^{\frac{1-h_{dj}h_{ij}}{2}},
\qquad j=1,\ldots,2^d.
\end{equation}
Thus, the column labels are of the form
$\pm z_1^{\alpha_1}\cdots z_{d-1}^{\alpha_{d-1}}$,
where $(\alpha_1,\ldots,\alpha_{d-1})\in\design_{d-1}$.
For $d=4$, the matrix $H$ and the corresponding monomial labeling are
\setcounter{MaxMatrixCols}{16}
{\footnotesize
\[
H=
\begin{pNiceMatrix}[first-row]
1 & z_1 & z_2 & z_1z_2
  & z_3 & z_1z_3 & z_2z_3 & z_1z_2z_3
  & -z_1z_2z_3 & -z_2z_3 & -z_1z_3 & -z_3
  & -z_1z_2 & -z_2 & -z_1 & -1\\
1 & -1 & 1 & -1 & 1 & -1 & 1 & -1
  & 1 & -1 & 1 & -1 & 1 & -1 & 1 & -1\\
1 & 1 & -1 & -1 & 1 & 1 & -1 & -1
  & 1 & 1 & -1 & -1 & 1 & 1 & -1 & -1\\
1 & 1 & 1 & 1 & -1 & -1 & -1 & -1
  & 1 & 1 & 1 & 1 & -1 & -1 & -1 & -1\\
1 & 1 & 1 & 1 & 1 & 1 & 1 & 1
  & -1 & -1 & -1 & -1 & -1 & -1 & -1 & -1
\end{pNiceMatrix}.
\]
}
We say that a family of signed monomials is independent if the corresponding columns of $H$ are linearly independent.
\section{Characterization of the extreme points of $\FFF_d(\pp)$}\label{sec:chextreme}

In this section we consider the problem of verifying whether a given pmf in $\FFF_d(\pp)$ is an \emph{extreme} pmf. More specifically,
for a pmf $f\in \FFF_d(\pp)$, let $S$ denote its support, $S=\supp(f)=\{j:f_j>0\}$, and let $|S|$ denote its cardinality.
Write $H_S$ and $(H_{\pp})_S$ for the submatrices with columns indexed by $S$, and let $\one_S$ denote the $|S|$-dimensional column vector of ones. Define
\[
\widetilde H_S=\begin{pmatrix}H_S\\\one_S^\top\end{pmatrix}.
\]
We study the exact relationship between the ranks of the matrices $H_S$, $(H_{\pp})_S$ and $\widetilde H_S$. Since $f \in \FFF_d(\pp)$, we have
\begin{equation}\label{eq:feasible}
(H_{\pp})_S\ff_S=\boldsymbol{0},\qquad \one_S^\top \ff_S=1,
\end{equation}
where $\ff_S$ is the subvector of $\ff$ with elements indexed by $S$.
We first show that $\one_S^\top\notin\rowspace((H_{\pp})_S)$. If $\one_S^\top$ were in the row space of $(H_{\pp})_S$, there would exist $a\in\RR^d$ such that $\one_S^\top=a^\top(H_{\pp})_S$. Multiplying by $\ff_S$ on the right gives
\[
\underbrace{\one_S^\top \ff_S}_{1}
=a^\top\underbrace{(H_{\pp})_S\ff_S}_{\boldsymbol{0}}=0,
\]
a contradiction. Therefore, adjoining $\one_S^\top$ to $(H_{\pp})_S$ increases the rank by exactly one.

On the other hand, since $(H_{\pp})_S=\frac12(H_S-\vv\one_S^\top)$, we have
\begin{equation}\label{eq:rowop}
\begin{pmatrix}(H_{\pp})_S\\\one_S^\top\end{pmatrix}
=\underbrace{\begin{pmatrix}\frac12 I_d&-\frac12 \vv\\\boldsymbol{0}^\top&1\end{pmatrix}}_{M}
\begin{pmatrix}H_S\\\one_S^\top\end{pmatrix}
=M\widetilde H_S.
\end{equation}
The matrix $M$ is invertible, with
\[
M^{-1}=\begin{pmatrix}2I_d&\vv\\\boldsymbol{0}^\top&1\end{pmatrix},\qquad \det M=2^{-d}.
\]
Hence the two augmented matrices in \eqref{eq:rowop} have the same rank, and
\begin{equation}\label{eq:rankidentity}
\rank(\widetilde H_S)=\rank((H_{\pp})_S)+1.
\end{equation}
This identity holds for every pmf in $\FFF_d(\pp)$, whether extreme or not.
In contrast, the difference $\rank(\widetilde H_S)-\rank(H_S)$ can equal either zero or one:
\[
\rank(\widetilde H_S)-\rank(H_S)=
\begin{cases}
0,&\one_S^\top\in\rowspace(H_S),\\
1,&\one_S^\top\notin\rowspace(H_S).
\end{cases}
\]
In Proposition \ref{prop:criterion} we now state a criterion that characterizes the extreme pmfs of $\FFF_d(\pp)$.
\begin{proposition}\label{prop:criterion}
For every pmf $f \in \FFF_d(\pp)$ with support $S$, the following statements are equivalent:
\begin{enumerate}
\item $f$ is an extreme point of $\mathcal C(\pp)$;
\item $f$ generates an extreme ray of $\mathcal C_{\pp}$;
\item $\dim\ker((H_{\pp})_S)=1$;
\item $\rank((H_{\pp})_S)=|S|-1$;
\item $\rank(\widetilde H_S)=|S|$.
\end{enumerate}
\end{proposition}
\begin{proof}
Since $\mathcal C_{\pp}$ is contained in the nonnegative orthant, every nonzero $\gg\in\mathcal C_{\pp}$ has $\one^\top \gg>0$ and can be normalized to a point of $\mathcal C(\pp)$. Thus extreme rays of $\mathcal C_{\pp}$ correspond exactly to extreme points of its normalized section $\mathcal C(\pp)$.
By \eqref{eq:feasible}, $\ff_S>0$ belongs to $\ker((H_{\pp})_S)$, so this kernel has dimension at least one.

Suppose first that $\dim\ker((H_{\pp})_S)>1$. Then there exists a nonzero vector $\ww_S\in\ker((H_{\pp})_S)$ that is not proportional to $\ff_S$. Define $\ww\in\mathbb R^{2^d}$ by setting $w_j=(\ww_S)_j$ for $j\in S$ and $w_j=0$ for $j\notin S$. By construction, $H_{\pp}\ww=\boldsymbol{0}$. Moreover, since $f_j>0$ for every $j\in S$ and $w_j=0$ outside $S$, we can choose $\varepsilon>0$ sufficiently small such that both $\ff+\varepsilon \ww$ and $\ff-\varepsilon \ww$ are nonnegative.
They belong to $\mathcal C_{\pp}$, and
\begin{equation}\label{eq:mix}
    \ff=\tfrac12(\ff+\varepsilon \ww)+\tfrac12(\ff-\varepsilon \ww).
\end{equation}
Since $\ww$ is not proportional to $\ff$, neither $\ff+\varepsilon \ww$ nor $\ff-\varepsilon \ww$ belongs to the ray generated by $f$. Therefore, the decomposition in \eqref{eq:mix}
shows that the ray generated by $f$ is not extreme.

Conversely, suppose $\dim\ker((H_{\pp})_S)=1$. If $\ff=\gg+\hh$ with $\gg,\hh\in\mathcal C_{\pp}$, nonnegativity implies that both $\gg$ and $\hh$ vanish outside $S$. Their restrictions lie in $\ker((H_{\pp})_S)=\operatorname{span}\{\ff_S\}$. Hence $\gg=\alpha \ff$ and $\hh=\beta \ff$ for some $\alpha,\beta\ge0$. Thus the ray generated by $f$ is extreme.
The rank-nullity theorem gives
\[
\dim\ker((H_{\pp})_S)=|S|-\rank((H_{\pp})_S),
\]
which establishes the equivalence of (3) and (4). Identity \eqref{eq:rankidentity} then proves the equivalence with (5).
\end{proof}
\begin{corollary}\label{cor:extr}
\begin{enumerate}
\item
Let $f\in\FFF_d(\pp)$ have support $S$.
If $\rank(H_S)=|S|$, then $f$ is an extreme
point of $\FFF_d(\pp)$.
\item Let $f\in\mathcal{B}_d(1/2)$ have support $S$.
If $\rank(H_S)=|S|-1$, then $f$ is an extreme
point of $\mathcal{S}$.
\end{enumerate}
\end{corollary}

\begin{proof}
\begin{enumerate}
\item
Since $\widetilde H_S$ is obtained by adding
a row to $H_S$, we have
\[
|S|=\rank(H_S)
\leq \rank(\widetilde H_S)
\leq |S|.
\]
Thus, $\rank(\widetilde H_S)=|S|$,
and the result follows from Proposition~\ref{prop:criterion}.

\item In this case $(H_{1/2})_S=\tfrac12H_S$, so that $\rank((H_{1/2})_S)=\rank(H_S)=|S|-1$, and Proposition \ref{prop:criterion} applies.
\end{enumerate}
\end{proof}

\begin{remark}[Geometric interpretation and support bound]
Let $h_j\in\{-1,1\}^d$, $j\in S$, denote the columns
of $H_S$. Recall that these points are affinely
independent if the only coefficients $\lambda_j$
satisfying
\[
\sum_{j\in S}\lambda_j h_j=\boldsymbol{0},
\qquad
\sum_{j\in S}\lambda_j=0
\]
are $\lambda_j=0$ for all $j\in S$.
Since
\[
\widetilde H_S=
\begin{pmatrix}
H_S\\
\one_S^\top
\end{pmatrix},
\]
affine independence is equivalent to
\[
\ker(\widetilde H_S)=\{\boldsymbol{0}\},
\]
or, equivalently,
\[
\rank(\widetilde H_S)=|S|.
\]
Thus, an extreme pmf represents $\vv$ as a convex
combination of affinely independent vertices of
the hypercube. These vertices define a simplex
whose relative interior contains $\vv$, since
$f_j>0$ for every $j\in S$.
Moreover, since $\widetilde H_S$ has $d+1$ rows,
every extreme pmf necessarily satisfies
\[
|S|\le d+1.
\]
This condition is necessary but not sufficient
for extremality.
\end{remark}
We conclude this section with Lemma~\ref{lemma:adpal}, which will be useful for establishing the extremality of certain mixtures of pmfs.
\begin{lemma}\label{lemma:adpal}
Let $H_S$ be the submatrix of $H$ consisting
of the columns $h_j$, $j\in S$, and suppose that
$\rank(H_S)=|S|$. Then:
\begin{enumerate}
    \item $H_S$ cannot contain both $h_j$ and
    $-h_j$ among its columns;
    \item for any $j\in S$, let
    \[
    H_S^j=(H_S\mid -h_j)
    \]
be the matrix obtained by appending the
    column $-h_j$ to $H_S$. Then
    \[
    \rank(\widetilde H_S^j)=|S|+1,
    \]
    where
    \[
    \widetilde H_S^j=
    \begin{pmatrix}
    H_S & -h_j\\
    \one_S^\top & 1
    \end{pmatrix}.
    \]
\end{enumerate}
\end{lemma}

\begin{proof}
\begin{enumerate}
    \item If both $h_j$ and $-h_j$ were columns
    of $H_S$, these columns would be linearly
    dependent, contradicting
    $\rank(H_S)=|S|$.

    \item Since $-h_j$ is a linear combination
    of the columns of $H_S$, we have
    \[
    \rank(H_S^j)=|S|.
    \]
    Moreover, the row vector
    $\one_{|S|+1}^\top$ does not belong to
    the row space of $H_S^j$.

    Indeed, otherwise there would exist
    $a\in\mathbb R^d$ such that
    \[
    a^\top H_S^j=\one_{|S|+1}^\top.
    \]
    In particular,
    \[
    a^\top h_j=1,
    \qquad
    a^\top(-h_j)=1,
    \]
    which is impossible.
    Therefore, appending the row
    $\one_{|S|+1}^\top$ increases the rank
    by one, yielding
    \[
    \rank(\widetilde H_S^j)
    =\rank(H_S^j)+1
    =|S|+1.
    \]
\end{enumerate}
\end{proof}
    \begin{example}
        Let us consider $\FFF_3(0.2,0.3,0.5)$, whose extreme pmfs are reported in Table~\ref{tab:extreme_pmfs} and have been computed by using 4ti2.
The extreme pmfs $r_2,\ldots,r_6$ and $r_8$ 
are supported on $d+1=4$ points, whereas $r_1$ and 
$r_7$ are supported on only three points.
For an extreme pmf with support $S$, 
Proposition~\ref{prop:criterion} yields
$\rank((H_{\pp})_S)=|S|-1$ and 
$\rank(\widetilde H_S)=|S|$.
In particular, if $|S|=4$, then
$\rank((H_{\pp})_S)=\rank(H_S)=3$ and
$\rank(\widetilde H_S)=4$.
If, instead, $|S|=3$, then
$\rank((H_{\pp})_S)=2$ and
$\rank(H_S)=\rank(\widetilde H_S)=3$.
\begin{table}[htbp]
\centering
\begin{tabular}{c|rrrrrrrr}
\hline
$\boldsymbol{x}$
& $r_1$ & $r_2$ & $r_3$ & $r_4$
& $r_5$ & $r_6$ & $r_7$ & $r_8$ \\
\hline
$(0,0,0)$ & 0   & 0.2 & 0.2 & 0.3 & 0.3 & 0.4 & 0.5 & 0.5 \\
$(1,0,0)$ & 0.2 & 0   & 0   & 0   & 0.2 & 0   & 0   & 0   \\
$(0,1,0)$ & 0.3 & 0.1 & 0.3 & 0   & 0   & 0.1 & 0   & 0   \\
$(1,1,0)$ & 0   & 0.2 & 0   & 0.2 & 0   & 0   & 0   & 0   \\
$(0,0,1)$ & 0.5 & 0.5 & 0.3 & 0.4 & 0.2 & 0.3 & 0   & 0.2 \\
$(1,0,1)$ & 0   & 0   & 0.2 & 0   & 0   & 0   & 0.2 & 0   \\
$(0,1,1)$ & 0   & 0   & 0   & 0.1 & 0.3 & 0   & 0.3 & 0.1 \\
$(1,1,1)$ & 0   & 0   & 0   & 0   & 0   & 0.2 & 0   & 0.2 \\
\hline
\end{tabular}
\caption{Extreme pmfs of the class
$\FFF_3(\pp)$ with
$\boldsymbol{p}=(0.2,0.3,0.5)$.}
\label{tab:extreme_pmfs}
\end{table}
Now consider the pmf
\[
f=(0.6,0,0,0.1,0.2,0,0,0.1)^T
\in \FFF_3(0.2,0.2,0.3).
\]
Although its support $S$ has cardinality $d+1=4$,
$f$ is not an extreme pmf, since $\rank(H_S)=2$.
Indeed, $f$ can be expressed as a convex combination
of two distinct extreme pmfs $r_1$ and $r_2$ of $\FFF_3(0.2,0.2,0.3)$:
\[
f=\frac{1}{2}r_1+\frac{1}{2}r_2,
\]
where
\[
r_1=(0.5,0,0,0.2,0.3,0,0,0)^T
\]
and
\[
r_2=(0.7,0,0,0,0.1,0,0,0.2)^T.
\]
This case shows that the condition $|S|\leq d+1$
is necessary but not sufficient for a pmf to be extreme.

\end{example}

\section{Algebraic representation}\label{MainR}

The monomial labels $h_j(\zz)$, $j=1,\ldots, 2^d$, defined in \eqref{eq:hpolentries} can be used to build a map
  $\mathcal{H}$ from $\FFF_d$ to the polynomial ring with rational coefficients $\mathbb{Q}[\zz]$, $\zz=(z_1, \ldots, z_{d-1})$, as

\begin{equation}\label{Eh}
\begin{split}
&\mathcal{H}: \FFF_d\rightarrow \QQ[\zz]\\
&\mathcal{H}:f\mapsto  P_f(\zz)=h(\zz)\ff,
\end{split}
\end{equation}
where $h(\zz)=(h_1(\zz),\ldots,h_{2^d}(\zz))$ is the $2^d$-dimensional row vector of monomial labels defined in \eqref{eq:hpolentries}.  It is straightforward to verify that
\begin{equation}\label{Eh2}
\begin{split}
P_f(\zz)=h(\zz)\ff=\sum_{\alpha\in \design_{d-1}}a_{\alpha}\zz^{\alpha},
\end{split}
\end{equation}
where
\begin{equation}\label{eq:a}
    a_{\alpha}= f(\xx)-f(\boldsymbol{1}- \xx), \qquad \alpha\in \mathcal{X}_{d-1}, \end{equation}
and $\xx=(\alpha,0)\in\design_d$ is the binary vector obtained by appending a $0$ to $\alpha$. We say that $\{\xx, \boldsymbol{1}-\xx\}$ is an atipodal pair.
    The map $\mathcal{H}$ was first introduced in \cite{fontana2024high} on the Fr\'echet class of symmetric Bernoulli distributions  $\BS:=\FFF_d(1/2)$, and then studied in \cite{mutti2025symmetric}. Here we extend the map to the whole $\FFF_d$.
The parameter $\mu_P$ defined by
\begin{equation}\label{eq:suma}        \mu_P:=\sum_{\alpha}|a_{\alpha}|
    \end{equation}
plays a key role in our algebraic representation.
In  \cite{fontana2024high} the authors  prove the following  Theorem \ref{Thm:map}, which characterizes the symmetric Bernoulli pmfs $\mathcal{S}$ in terms of the polynomial representation. Indeed, $\mathcal{S}$ is mapped into the ideal of points  $\II$ of  polynomials   which vanish at the points $\mathcal{P}=\{\cc_j, j=1,\ldots,d \}$, where  $\cc_j=(1,\ldots,1, \underbrace{-1}_\text{j-th element},1, \ldots,1)$, $j=1,\ldots, d-1$, and $\cc_d=(1,\ldots, 1)$. For $d=3$ we have $\cc_1=(-1,1)$, $\cc_2=(1,-1)$ and $\cc_3=(1,1)$.
\begin{theorem}\label{Thm:map}
The map $\mathcal{H}$ maps $\BS$ into polynomials $P(\zz)=\sum_{\alpha}a_{\alpha}\zz^{\alpha}\in \QQ[\zz]$, $\alpha\in\{0,1\}^{d-1}$, of  the ideal $\II$. The Gr\"obner basis of $\II$ with respect to the lexicographic order is $GB=\{G_i(\zz)=z_i^2-1, \ G_{ik}(\zz)=1-z_i-z_k+z_iz_k\,:\, i,k=1,\ldots, {d-1}, \ i<k\}$.
\end{theorem}
Since for any $f\in \FFF_d$ we have  $P_{f}(\zz)\in \mathbb{Q}[\zz]$, by the division algorithm we can write \begin{equation*}P_{f}(\zz)=P_{\II}(\zz)+R_f(\zz),\end{equation*}
where $P_{\II}(\zz)\in \II$ and the remainder $R_f(\zz)$ is a representative of $P_f(\zz)$ in the quotient space $\mathbb{Q}[\zz]/\II$.
A basis of the quotient space $\mathbb{Q}[\zz]/\II$ with respect to the Gr\"obner basis GB is $\{1,z_1,\ldots, z_{d-1}\}$, as proved in \cite{fontana2024high}, and therefore any remainder $R(\zz)$ has the form $R(\zz)=\sum_{j=0}^{d-1}a^R_jz_j$, with the convention $z_0=1$. Given the basis GB, the remainder of a polynomial $P(\zz)$ is uniquely defined.
In \cite{fontana2024high}, the authors introduce the fundamental polynomials of the ideal $\II$, defined as
\begin{equation*}F_{j_1,\ldots, j_n}(\zz)=\pi_{j_1,\ldots, j_n}(\zz)-R_{j_1,\ldots, j_n}(\zz)=z_{j_1}\cdots z_{j_n}-\sum_{i=1}^nz_{j_i}+n-1,\end{equation*}
where $\pi_{j_1,\ldots, j_n}(\zz)=z_{j_1}\cdots z_{j_n}$, $2\le n\le d-1$, and $R_{j_1,\ldots, j_n}(\zz)$ is its remainder, and they prove that
all the multilinear polynomials $P(\zz)\in \II$ are linear combinations of the fundamental polynomials.
The next Theorem \ref{Thm:mapgen} generalizes Theorem \ref{Thm:map} to any $f\in \FFF_d$. We need the preliminary Lemma \ref{prop:resto1}.

\begin{lemma}\label{prop:resto1}
If $f\in\FFF_d(\pp)$, we have $P_f(\cc_j)=1-2p_j$, $j=1,\ldots, d$.    \end{lemma}
\begin{proof}
Let $H[j,\cdot]$ be the $j$-th row of $H$. By construction, $h(\cc_j)=H[j,\cdot]$, and therefore
\begin{equation*}
    P_{f}(\cc_j)=H[j,\cdot]\ff=1-2p_j, \qquad j=1,\ldots, d.
\end{equation*}
  \end{proof}

\begin{theorem}\label{Thm:mapgen}
The map $\mathcal{H}$ maps any $\ff\in \FFF_d$ into a polynomial $P_{f}(\zz)$, such that \begin{equation}\label{eq:mu}\mu_{P_{f}}\leq1.\end{equation}
     Furthermore, if $f\in\FFF_d(\pp)$, then
    $P_f(\zz)=P_{\II}(\zz)+R_f(\zz)$, with $P_{\II}(\zz)\in \II$, and
    $R_f(\zz)$ satisfies $R_f(\cc_j)=1-2p_j$, $j=1,\ldots, d.$
\end{theorem}
    \begin{proof}
     The proof of \eqref{eq:mu} easily follows observing that
    \begin{equation}
    \sum_{\alpha}|a_{\alpha}|\leq \sum_{\alpha} \big(|f(\xx)|+|f(\boldsymbol{1}-\xx)|\big)=1,\qquad \xx=(\alpha,0).
    \end{equation}
    By the division algorithm, $P_f(\zz)=P_{\II}(\zz)+R_f(\zz)$ with $P_{\II}(\zz)\in \II$. Since $P_{\II}(\cc_j)=0$, Lemma~\ref{prop:resto1} gives $R_f(\cc_j)=P_f(\cc_j)=1-2p_j$, $j=1,\ldots, d$.
    \end{proof}

A direct consequence of Theorem \ref{Thm:mapgen} is that the map $\mathcal{H}$ is  not surjective. Indeed, if $P(\zz)\in \mathbb{Q}[\zz]$ is such that $\mu_P>1$, then $\mathcal{H}^{-1}(P(\zz))=\emptyset$.   We denote by $\mathcal{C}_{\mathcal{H}}$ the image of $\FFF_d$ through $\mathcal{H}$.
The map $\mathcal{H}$ is not injective either.
	Indeed, the authors of \cite{fontana2024high} find a basis of the kernel $\ker(\HHH)$ of the map, i.e.\@ of the set of pmfs $f$ such that $\HHH(f)=0$.
	A basis of the kernel is the set
	\begin{equation} \label{basis_kernel}
		\begin{split}
			\mathcal{B}_K
			&= \big\{
			f \in \BS : \exists \xx \in \design_d \text{ such that } f(\xx)=f(\boldsymbol{1}_d - \xx) = \tfrac{1}{2}
			\big\}
			\\
			&= \big\{
			\big(\tfrac{1}{2},0,0,\ldots,0,0,\tfrac{1}{2} \big);
			\big(0,\tfrac{1}{2},0,\ldots,0,\tfrac{1}{2},0 \big);
			\big(0,0,\tfrac{1}{2},\ldots,\tfrac{1}{2},0,0 \big);
			\ldots \big\}.
		\end{split}
	\end{equation}
	Notice that if $f \in \mathcal{B}_K$, then it has support on two points.
	We denote by $\BP$ the class of $d$-dimensional palindromic Bernoulli pmfs, i.e.\@ the pmfs $f$ of Bernoulli random vectors such that $f(\xx) = f(\boldsymbol{1}_d - \xx)$  for every $\xx \in \design_d$ (see \cite{marchetti2016palindromic} as a reference for palindromic distributions).
	\cite{mutti2025symmetric} proved that
			the kernel of the map $\HHH$ coincides with the set $\BP$ of palindromic Bernoulli distributions, i.e.\@ $\ker(\HHH) = \BP$. The palindromic distributions form a convex polytope with extreme points $\mathcal{B}_K$.  The pmfs of the basis $\mathcal{B}_K$  in~\eqref{basis_kernel} are also extreme points of the whole polytope $\BS$.
  Although $\mathcal{H}$ is not surjective, it is possible  to associate a pmf with any non-null polynomial.
	In \cite{fontana2024high}, the authors suggest an algorithm to find a particular distribution $f^P$ from a given polynomial
    $P(\zz)\in \II$, which they call the type-0 pmf.
	The algorithm, extended  to any  polynomial, provides a pmf in $\FFF_d$ and it is reported in Table~\ref{type0_algorithm}.
	\begin{table}[tb]
		\centering
		\begin{tabular}{l}
			\toprule
			\textbf{Algorithm 1}
			\\
			\midrule
			\textbf{Input}: A polynomial $P(\zz) = \sum_{\alpha \in \mathcal{X}_{d-1}} a_{\alpha} \zz^{\alpha} \in \mathbb{Q}[z_1,\ldots, z_{d-1}]$, $P(\zz) \not\equiv 0$.
			\\
			\midrule
			For each $\alpha \in \mathcal{X}_{d-1}$:
			\\
			\quad if $a_{\alpha} \ge 0$, then $f^P(\xx) = a_{\alpha}$ and $f^P(\boldsymbol{1}_d - \xx) = 0$, for $\xx=(\alpha,0)$;
			\\
			\quad if $a_{\alpha} < 0$, then $f^P(\xx) = 0$ and $f^P(\boldsymbol{1}_d - \xx) = -a_{\alpha}$, for $\xx=(\alpha,0)$.
			\\
			Normalize $\ff^P$ getting, with a small abuse of notation, $\ff^P = \ff^P / (\sum_{\xx \in \design_d} f^{P}(\xx))$.
			\\
			\midrule
			\textbf{Output}: A pmf $\ff^P = (f^P_1,\ldots,f^P_{2^d}) \in \FFF_d$.
			\\
			\bottomrule
		\end{tabular}
		\caption{\emph{Algorithm to generate the type-0 probability mass function associated with $P(\zz)$.}}
		\label{type0_algorithm}
	\end{table}
	Algorithm 1 in Table \ref{type0_algorithm} associates the same type-0 pmf with all the polynomials that differ by a positive multiplicative constant.
    \begin{proposition}
    If $f^P$ is a type-0 pmf, i.e.\@ if $f^P$ is the type-0 pmf of a polynomial $P(\zz)$,   and $\mathcal{H}(f^P)=P_0(\zz)$, we have
    \begin{equation}
        \mu_0:=\sum_{\alpha}|a^0_{\alpha}|= 1.
    \end{equation}
    In particular, $P_0(\zz)=P(\zz)/\mu_P$.
    \end{proposition}
   
    \begin{proof}
    By construction we have $f^P(\xx)=0$ or $f^P(\boldsymbol{1}-\xx)=0$, therefore
\begin{equation}
    \sum_{\alpha}|a^0_{\alpha}|=\sum_{\alpha}|f^P(\xx)-f^P(\boldsymbol{1}-\xx)| = \sum_{\alpha}\big(|f^P(\xx)|+|f^P(\boldsymbol{1}-\xx)|\big)=1.
\end{equation}
To prove the last statement, let $P(\zz)=\sum_{\alpha}a_{\alpha}\zz^{\alpha}$ and $\xx=\alpha//0$. Before normalization, Algorithm 1 assigns mass $a_{\alpha}$ to $\xx$ if $a_{\alpha}\geq 0$, and mass $-a_{\alpha}$ to $\boldsymbol{1}-\xx$ if $a_{\alpha}<0$. The total mass is therefore $\sum_{\alpha}|a_{\alpha}|=\mu_P$, and after normalization
\[
f^P(\xx)-f^P(\boldsymbol{1}-\xx)=\frac{a_{\alpha}}{\mu_P},\qquad \alpha\in\design_{d-1}.
\]
By Equation~\eqref{eq:a}, $a^0_{\alpha}=f^P(\xx)-f^P(\boldsymbol{1}-\xx)=a_{\alpha}/\mu_P$ for every $\alpha$, that is $P_0(\zz)=P(\zz)/\mu_P$.
\end{proof}
	Algorithm 1 is based on  the following equivalence between polynomials.
	\begin{definition} \label{def:EquivalentPolynomial}
		Two polynomials $P(\zz)$ and $Q(\zz)$  are equivalent, denoted by $P(\zz) \simeq Q(\zz)$, if there exists a constant $\lambda > 0$, $\lambda\in \mathbb{Q}$, such that $P(\zz) = \lambda Q(\zz)$.
		We denote by $[P(\zz)] = \{ Q(\zz) \in \mathbb{Q}[\zz]: Q(\zz) \simeq P(\zz) \}$ the set of all the polynomials equivalent to $P(\zz)$.
	\end{definition}
	The following proposition is proved in \cite{mutti2025symmetric} for polynomials in $\II$; the proof for any polynomial in $\QQ[\zz]$ is similar.
	\begin{proposition} \label{prop:EquivalentPolynomials}
		Two equivalent polynomials generate the same type-0 pmf.
	\end{proposition}
Notice that if $P(\zz)\in \II$, then $f^P\in \mathcal{S}$. In general, 
if we choose a polynomial $P(\zz)$ such that
$P(\cc_j)=\tilde{\vv}\notin (-1,1)$, $j=1,\ldots,d$
the vector $\pp=(\boldsymbol{1}-\tilde{\vv})/2$ is not  a point of $(0,1)^d$, and therefore it does not necessarily identify a Fr\'echet class. 

The polynomial coding leads to a simple polynomial test to verify whether a pmf $\ff\in \mathcal{S}$ is an extreme point.  We recall that an extreme point has support on at most $d+1$ points.
\begin{lemma}\label{lemma}
If  $r\in \mathcal{S}$ is an extreme point, $r\notin\mathcal{B}_K$, and $P_r(\zz)=h(\zz)\rr$, then  $\mathcal{M}_{r}=\{h_{\alpha}(\zz)=\operatorname{sign}(a^r_{\alpha})\zz^{\alpha}: a^{r}_{\alpha}\neq 0\}$ is made of $\#\mathcal{M}_{r}-1$ independent monomials plus a dependent one (i.e., the corresponding columns of $H$ have rank $\#\mathcal{M}_{r}-1$). Conversely, given $P(\zz)\in\II$ such that
  $\mathcal{M}_P=\{h_{\alpha}(\zz)=\operatorname{sign}(a^P_{\alpha})\zz^{\alpha}: a^{P}_{\alpha}\neq 0\}$ is made of $\#\mathcal{M}_{P}-1$ independent monomials plus a dependent one, the type-0 pmf $r=f^P$ is an extreme point of $\mathcal{S}.$
    \end{lemma}
    \begin{proof}
    Let $\rr\notin\mathcal{B}_K$ be an extreme point, and $S$ its support. By Proposition \ref{prop:criterion} we have $\operatorname{rank} (H_{1/2})_S=|S|-1$, hence $\operatorname{rank} H_S=|S|-1$, since $(H_{1/2})_S=\tfrac12 H_S$. We show that $S$ does not contain two antipodal points $\xx$ and $\boldsymbol{1}-\xx$. Otherwise, the vector with entries equal to $1$ in the positions of $\xx$ and $\boldsymbol{1}-\xx$ and $0$ elsewhere would belong to $\ker((H_{1/2})_S)$; since this kernel is spanned by $\rr_S$ (Proposition~\ref{prop:criterion}), $\rr$ would be supported on $\{\xx,\boldsymbol{1}-\xx\}$ with $r(\xx)=r(\boldsymbol{1}-\xx)=1/2$, i.e., $\rr\in\mathcal{B}_K$, a contradiction. Therefore $a^r_\alpha\neq0$ if and only if exactly one of the points $\xx=(\alpha,0)$ and $\boldsymbol{1}-\xx$ belongs to $S$, and the assertion follows observing that the columns of $H_S$ are the columns labeled by the monomials in  $\mathcal{M}_{r}$.
Conversely, let  $S$ be the support of the type-0 pmf $\rr$ of $P(\zz)$. By construction of the type-0 pmf, the columns of $H_S$ are the columns labeled by the monomials in  $\mathcal{M}_{P}$; therefore $\operatorname{rank} H_S=|S|-1$. Since $(H_{1/2})_S=\tfrac{1}{2}H_S$, we also have $\operatorname{rank} (H_{1/2})_S=|S|-1$ and, by Proposition \ref{prop:criterion}, $r$ is an extreme point.
    \end{proof}
\begin{remark}
    A direct consequence of Lemma \ref{lemma} is that all the type-0 pmfs associated with the fundamental polynomials are extreme points, as already proved in \cite{fontana2024high} in a slightly more general framework. \end{remark}

    The algebraic representation provides a unique representation of each pmf  as a convex combination of a palindromic and a type-0 pmf. We need a preliminary
	 Lemma~\ref{prop:inverseMap}, that extends Proposition 4 in \cite{mutti2025symmetric} and characterizes the set $\HHH^{-1}[P(\zz)] := \big\{f \in \FFF_d : \HHH(f) \in[ P(\zz)] \big\}$, that is, the set of all the pmfs mapped by $\mathcal{H}$ into a polynomial equivalent to $P(\zz)$.
     \begin{remark}
         Notice that, while $\mathcal{H}^{-1}(P(\zz))$ can be empty, $\mathcal{H}^{-1}[P(\zz)]$ is never empty for $P(\zz)\not\equiv 0$, since it contains the type-0 pmf associated with $P(\zz)$, which always exists.
     \end{remark}

	\begin{lemma} \label{prop:inverseMap}
		Consider a polynomial $P(\zz)  \in \mathbb{Q}[\zz]$, $P(\zz)\not\equiv 0$.
		Then,
		\begin{equation*}
			\HHH^{-1}[P(\zz)] = \big\{f\in \FFF_d: f = \mu f^P + (1-\mu) g\text{, with } g \in \BP, \mu \in (0,1] \big\},
		\end{equation*}
		where $f^P$ is the type-0 pmf of $P(\zz)$.
	\end{lemma}
    \begin{proof}
    Without loss of generality we choose $P_0(\zz)=\mathcal{H}(f^P)$ as the representative of $[P(\zz)]$. By construction, $\sum_{\alpha}|a^0_{\alpha}|=1.$
        Let $A= \big\{f\in \FFF_d: f = \mu f^P + (1-\mu) g\text{, with } g \in \BP, \mu \in (0,1] \big\}$. Obviously
        $A\subseteq \HHH^{-1}[P(\zz)]$; indeed
        \begin{equation}
            \mathcal{H}(f)=\mu\mathcal{H}(f^P)+(1-\mu)\mathcal{H}(g)=\mu P_0(\zz)\in [P(\zz)].
        \end{equation}
 We now show that $\mathcal{H}^{-1}[P(\zz)]\subseteq A$. Let $f\in \mathcal{H}^{-1}[P(\zz)].$ Then $\mathcal{H}(f)=Q(\zz)=\mu P_0(\zz)$  for some $\mu>0$. Since
\begin{equation}
    \sum_{\alpha}|a^Q_{\alpha}|\leq1
\text{
and }
    \sum_{\alpha}|a^0_{\alpha}|=1,
\end{equation}
we have $\mu\leq 1$ and $\aa^Q=\mu \aa^0$, where $\aa^P=(a_{\alpha}^P:\,\alpha\in \design_{d-1})$ for any polynomial $P$.
 We now prove that for any $\xx\in \design_d$, $f(\xx)-\mu f^P(\xx)\geq0$. By construction, $\aa^Q=\mu \aa^0$ implies
        $f(\xx)-f(\boldsymbol{1}-\xx)=\mu (f^P(\xx)-f^{P}(\boldsymbol{1}-\xx))$. Since $\ff^P$ is type-0, we have  two cases: $f^P(\xx)=0$ or $f^P(\boldsymbol{1}-\xx)=0$.
        If $f^P(\xx)=0$, then $f(\xx)-f(\boldsymbol{1}-\xx)=-\mu f^P(\boldsymbol{1}-\xx)$; thus $f(\xx)-\mu f^P(\xx)=f(\xx)\geq0$ and $f(\boldsymbol{1}-\xx)-\mu f^P(\boldsymbol{1}-\xx)=f(\xx)\geq0$.
         If $f^P(\boldsymbol{1}-\xx)=0$, then $f(\xx)-f(\boldsymbol{1}-\xx)=\mu f^P(\xx)$; thus $f(\xx)-\mu f^P(\xx)=f(\boldsymbol{1}-\xx)\geq0$ and $f(\boldsymbol{1}-\xx)-\mu f^P(\boldsymbol{1}-\xx)=f(\boldsymbol{1}-\xx)\geq0$.

        If $\mu=1$, then $f-f^P\geq0$ and both $f$ and $f^P$ sum to one, so that $f=f^P\in A$. If $\mu<1$, let $g(\xx)=\frac{f(\xx)-\mu f^P(\xx)}{1-\mu}.$ We have $g\in \FFF_d$, since $g\geq0$ and $\sum_{\xx}g(\xx)=1$, and $\mathcal{H}(g)=\big(\mathcal{H}(f)-\mu \mathcal{H}(f^P)\big)/(1-\mu)=0$; thus $g\in \ker(\mathcal{H})=\BP,$ and this completes the proof.

\end{proof}


The following  unique decomposition of any pmf $f$ in $\FFF_d$ follows from the algebraic representation, and is proved building on Lemma \ref{prop:inverseMap}.
\begin{theorem}\label{thm:decomposition}
For any $f\in \FFF_d$ it holds
\begin{equation}\label{eq:representation}
f=\mu_P f^P+(1-\mu_P)g,
\end{equation}
where $f^P$ is the type-0 pmf of $\mathcal{H}(f)=P(\zz)$, $g\in \BP$.
    \end{theorem}
       \begin{proof}
By Theorem~\ref{Thm:mapgen}, $\mu_P\leq1$. If $P(\zz)\equiv0$, then $f=g\in\ker(\mathcal{H})$.
Let $P(\zz)\not\equiv0$ and $P_0(\zz)=\mathcal{H}(f^P)$. We have $\mu_0=1$ and
$f\in \mathcal{H}^{-1}[P_0(\zz)]$, thus $\mathcal{H}(f)=\mu_P P_0(\zz)$ and $\aa=\mu_P \aa^0$.
If $\mu_P=1$, then $P(\zz)=P_0(\zz)$ and $f=f^P$. If $\mu_P<1$, then
$g=\frac{f-\mu_P f^P}{1-\mu_P}\geq 0$ (see the proof of Lemma~\ref{prop:inverseMap})
and $g\in\ker(\mathcal{H})=\BP$.
\end{proof}
\begin{remark}
Notice that the decomposition in \eqref{eq:representation} easily derives from a geometrical argument.
Let $\ff\in \FFF_d\subset \RR^{2^d}$; we can write
$\ff=\hh+\gg'$, where $h_j=\max\{f_j-f_{2^d+1-j}, 0\}$, $j=1,\ldots, 2^d$, and $\gg'=\ff-\hh$. Then, if $\mu=\sum_{j=1}^{2^d}h_j$ ($=\mu_P$) and $0<\mu<1$, we have $\ff=\mu\frac{\hh}{\mu}+(1-\mu)\frac{\gg'}{1-\mu}$, with $\ff^{P}=\frac{\hh}{\mu}\in \FFF_d(\yy)$ and $\gg=\frac{\gg'}{1-\mu}\in \ker(\mathcal{H}).$
We also notice that Theorem \ref{thm:decomposition} uniquely associates a palindromic pmf with any Bernoulli pmf such that $\mu_P<1$.
\end{remark}
\begin{proposition} \label{cor:inverseMap}
		Consider a polynomial $P(\zz)  \in \mathbb{Q}[\zz]$, $P(\zz)\not\equiv0$, and let $\mu_P\leq 1$.
		Then,
		\begin{equation*}
			\HHH^{-1}(P(\zz)) = \big\{f\in \FFF_d: f = \mu_P f^P + (1-\mu_P) g\text{, with } g \in \BP \big\},
		\end{equation*}
		where $\ff^P$ is the type-0 pmf of $P(\zz)$. If the remainder $R(\zz)$ of $P(\zz)$ satisfies $R(\cc_j)=1-2p_j$, $j=1,\ldots, d$, for some $\pp\in[0,1]^d$, then for any $g\in \BP$,
    \begin{equation}\label{eq:deck}
        f=\mu_P f^P+(1-\mu_P)g
    \end{equation}
   belongs to $\FFF_d(\pp)$; furthermore, $f^P\in \FFF_d(\yy)$ with $y_j=\frac{2p_j-1+\mu_P}{2\mu_P}$, $j=1,\ldots, d$.
	\end{proposition}
    \begin{proof}
 Let $A= \big\{f\in \FFF_d: f = \mu_P f^P + (1-\mu_P) g\text{, with } g \in \BP \big\}$. We show that
        $A\subseteq \HHH^{-1}(P(\zz))$. Indeed, let $P_0(\zz):=\mathcal{H}(f^P)$; then
        \begin{equation}
            \mathcal{H}(f)=\mu_P\mathcal{H}(f^P)+(1-\mu_P)\mathcal{H}(g)=\mu_PP_0(\zz)=P(\zz).
        \end{equation}
        Since $A\subseteq \HHH^{-1}(P(\zz))$, we have $\HHH^{-1}(P(\zz))\neq \emptyset$.
Let now $f\in \HHH^{-1}(P(\zz))$. We have $\mathcal{H}(f)=P(\zz)$, thus $f\in \mathcal{H}^{-1}[P(\zz)]$ and, by Lemma \ref{prop:inverseMap}, $f = \mu f^P + (1-\mu) g$ for some $\mu\in(0,1]$ and $g\in\BP$. Since $\mu P_0(\zz)=\mathcal{H}(f)=P(\zz)=\mu_PP_0(\zz)$, we have $\mu=\mu_P$.

Let now $R(\cc_j)=1-2p_j$, $j=1,\ldots, d$. By linearity of $\mathcal{H}$, we have $\mathcal{H}(f)=\mu_P \mathcal{H}(f^P)+(1-\mu_P)\mathcal{H}(g)=\mu_P P_0(\zz)=P(\zz).$ Since $P_f(\cc_j)=H[j,\cdot]\ff=1-2E[X_j]$ (see the proof of Lemma~\ref{prop:resto1}) and $P_f(\cc_j)=R(\cc_j)=1-2p_j$, we have $f\in\FFF_d(\pp)$. Since $P_0(\zz)=P(\zz)/\mu_P,$ we have $R_0(\zz)=R(\zz)/\mu_P.$ Therefore $R_0(\cc_j)=(1-2p_j)/\mu_P$. Let $y_j=\frac{2p_j-1+\mu_P}{2\mu_P}$; then $R_0(\cc_j)=1-2y_j$ and $f^P\in \FFF_d(\yy) $.

    \end{proof}
Proposition \ref{cor:inverseMap} implies  that if $P(\zz)$ is such that $\mu_P=1$, then $f^{P}\in \FFF_d(\pp),$ and $\mathcal{H}^{-1}(P(\zz))=\{f^{P}\}$.

\begin{corollary}\label{cor:fpius}
   Let  $P(\zz)$ satisfy $\mu_{P}<1$, let its remainder satisfy $R(\cc_j)=1-2p_j$, $j=1,\ldots, d$, and let $f^P$ be its type-0 pmf. Then, for any $s\in  \mathcal{S}$,
    \begin{equation}\label{eq:decs}
        f=\mu_P f^{P}+(1-\mu_P)s
    \end{equation}
   belongs to $ \FFF_d(\pp)$;  furthermore, $f^P\in \FFF_d(\yy)$ with $y_j=\frac{2p_j-1+\mu_P}{2\mu_P}$, $j=1,\ldots, d$.
\end{corollary}
\begin{proof}
By Proposition~\ref{cor:inverseMap}, $f^P\in \FFF_d(\yy)$. Since $s\in\mathcal{S}$, the $j$-th mean of $f$ is $\mu_P y_j+(1-\mu_P)\tfrac12=\frac{2p_j-1+\mu_P}{2}+\frac{1-\mu_P}{2}=p_j$.
\end{proof}

We notice that if $f$ satisfies \eqref{eq:deck}, then $\mathcal{H}(f)=P(\zz)$, while if $f$ satisfies \eqref{eq:decs} this is not necessarily true.
\begin{remark}
The pmfs $f$ and $f^P$ in \eqref{eq:representation} belong to the same  Fr\'echet class if and only if either $\mu_P=1$ (in which case $f=f^P$) or $f, f^P\in \BS$.
Indeed,
    from \eqref{eq:representation} we have
    $
        P_{f}(\zz)=\mu_P P_0(\zz),
   $
   where $\mathcal{H}(f^P)=P_0(\zz)$ and $\mu_0=1$.
    Therefore $R_f(\zz)=\mu_P R_0(\zz)$, where $R_0(\zz)$ is the remainder of $P_0(\zz)$, i.e.\@  the polynomials associated with $f$ and $f^P$ have different remainders, unless $\mu_P=1$ or $R_f(\zz)=0$, which means $f, f^P\in \BS$. From a statistical perspective, this means that the palindromic and, more generally, the symmetric components of a pmf affect the means.
\end{remark}
The following section addresses the problem of using the polynomial representation to build (extreme) pmfs in a given Fr\'echet class. A key role is played by the remainder.

\section{Generation of Fr\'echet classes}\label{sec:generation}
It is well known that $\FFF_d(\pp)\neq \emptyset$ for any $\pp\in (0,1)^d$. Indeed, it suffices to consider the pmf of $d$ independent Bernoulli variables with mean vector $\pp$.
There are at least two other pmfs in the class $\FFF_d(\pp)$ that we can easily construct:  the upper Fr\'echet bound and a pmf built in \cite{bernard2017robust} that corresponds to extremal negative dependence. Furthermore, in \cite{fontana2018representation} the authors prove that $\FFF_d(\pp)$ is a convex polytope and that in low dimension its extreme points can be found using the software 4ti2 \cite{4ti2}. In these cases we can generate all the pmfs in the Fr\'echet class. However, the number of extreme points rapidly increases with the dimension and finding them all  becomes computationally infeasible. Therefore, generating many pmfs in high dimension  is a difficult task, which, for the class with equal $p_i$'s, has been addressed using the algebraic approach in \cite{fontana2024high}. Here, we address this task  for any $\pp$ using the algebraic approach in Section \ref{sec:alg} and the complementary geometrical approach in Section \ref{sec:geom}.

\subsection{Algebraic approach}\label{sec:alg}

Building on Theorem \ref{Thm:mapgen}, we define a map  $\mathcal{H}_{\II}$ from $\FFF_d$ to the quotient space $\mathbb{Q}[\zz]/\II$ as

\begin{equation}\label{Eh:I}
\begin{split}
&\mathcal{H}_{\II}: \FFF_d\rightarrow \QQ[\zz]/\II\\
&\mathcal{H}_{\II}:f\mapsto  R_f(\zz),
\end{split}
\end{equation}
where $R_f(\zz)$ is the remainder of $P_f(\zz)$, that, $P_f(\zz)=P_{\II}(\zz)+R_{f}(\zz)$ with $P_{\II}(\zz)\in \II.$ The map is well defined because, given the Gr\"obner basis, the remainder is unique.
As already mentioned, a basis of the quotient space $\mathbb{Q}[\zz]/\II$ with respect to the Gr\"obner basis GB is $\{1,z_1,\ldots, z_{d-1}\}$ and  a remainder $R(\zz)$ has the form $R(\zz)=\sum_{j=0}^{d-1}a^R_jz_j$, with the convention $z_0=1$.
\begin{proposition}
    If $R(\zz)$ satisfies $R(\cc_j)=1-2p_j$ for some $\pp\in[0,1]^d$, then $\FFF_d(\pp)= \mathcal{H}_{\II}^{-1}(R(\zz)).$
\end{proposition}

\begin{proof}
    The $d$ conditions  $R(\cc_j)=1-2p_j$ give a linear system with a unique solution $\aa^R$. If $\ff\in \FFF_d(\pp)$, then $\mathcal{H}_{\II}(\ff)=R_f(\zz),$ which is the unique remainder satisfying $R(\cc_j)=1-2p_j$; thus $R_{f}(\zz)=R(\zz)$ and $\ff\in \mathcal{H}^{-1}_{\II}(R(\zz))$. Conversely, if $\ff\in \mathcal{H}^{-1}_{\II}(R(\zz))$, then $\mathcal{H}(\ff)$ has remainder $R(\zz)$, so that $P_{f}(\cc_j)=1-2p_j$ and therefore $\ff\in \FFF_d(\pp)$.
\end{proof}
As a consequence, to generate a Fr\'echet class $\FFF_d(\pp)$ we start from the remainders in $\mathbb{Q}[\zz]/\II$.
We first list  the main consequences of the results proved so far.
\begin{enumerate}

    \item\label{Point:p} Given $f\in \FFF_d(\pp)$, $R_{f}(\cc_j)=1-2p_j$, $j=1,\ldots, d$.
           \item \label{Point:mu} It is possible that $\mu_R>1$; in this case $\mathcal{H}^{-1}(R(\zz))=\emptyset,$ that is, there is no pmf in the Fr\'echet class identified by $R$ with support included in the set of points $\{ \boldsymbol{1}, \boldsymbol{0},  \ee_j,  \boldsymbol{1}-\ee_j, \ j=1,\ldots, d-1\}$, where $\ee_j$ is the canonical basis of $\RR^d$.
    \item\label{Point:type0} Any remainder $R(\zz)\not\equiv 0$ has a type-0 pmf and, if $f^R$ is the type-0 pmf associated with $R(\zz)$,
\begin{equation}\label{eq:KerRem}
		\HHH^{-1}[R(\zz)] = \big\{f\in \FFF_d: f = \mu f^R + (1-\mu) g\text{, with } g \in \BP, \mu \in (0,1] \big\}.
		\end{equation}
        \item\label{Point:inverse} If $R(\cc_j)=1-2p_j$, $j=1,\ldots, d$, and $\mu_R< 1$, then, by Proposition \ref{cor:inverseMap}, $\mathcal{H}^{-1}(R(\zz))\neq \emptyset$. Furthermore,  by Corollary~\ref{cor:fpius}, the pmf $f=\mu_R f^R+(1-\mu_R)g$  belongs to $\FFF_d(\pp)$ for any $g\in \BS$; if $g\in\mathcal{B}_K$, it has support on at most $d+2$ points.
\item\label{Point:inverseclass} Let $R(\cc_j)=1-2p_j$, $j=1,\ldots, d$.  If $\ff\in \HHH^{-1}(R(\zz))$, then $\ff$ and $\ff^R$ belong to the same Fr\'echet class if and only if $\mu_R=1$, and in this case $\ff=\ff^R$.
\end{enumerate}
From Point \ref{Point:p}, given $\pp$, we can find a remainder $R(\zz)\in \mathbb{Q}[\zz]/\II$ that satisfies
\begin{equation}\label{eq:SystemRem}
R(\cc_j)=1-2p_j, \qquad j=1,\ldots,d.
    \end{equation}
Equation~\eqref{eq:SystemRem} is a linear system with a unique solution $\aa^R$. As already noticed in Point \ref{Point:mu}, it is possible to have $\mu_R>1$.
In this case $\mathcal{H}^{-1}(R(\zz))=\emptyset$ and we cannot use directly the remainder to find a pmf in $\FFF_d(\pp)$. Indeed, in this case we need to complement the algebraic approach with the geometrical one. We discuss this below, after having  addressed the simpler case $\mu_R\leq1$.

{\bf Case $\mu_R\leq 1$.}
Let $\pp\in(0,1)^d$ be such that $R(\zz)$ satisfies $\mu_R<1$. By Proposition \ref{cor:inverseMap}, we have
\begin{equation*}
			\HHH^{-1}(R(\zz)) = \big\{f\in \FFF_d: f = \mu_R f^R + (1-\mu_R) g\text{, with } g \in \BP\big\},
		\end{equation*}
and, by Proposition \ref{cor:inverseMap}, $\HHH^{-1}(R(\zz))\subseteq \FFF_d(\pp)$. Corollary \ref{cor:fpius} implies that for any $s\in \mathcal{S}$
\begin{equation}\label{eq:decR}
    f=\mu_Rf^R+(1-\mu_R)s\in \FFF_d(\pp).
\end{equation}
The following remark highlights that $s$ in \eqref{eq:decR} can be derived starting from a polynomial in $\II$.
\begin{remark}
Let $R(\zz)$ be such that $R(\cc_j)=1-2p_j$, $j=1,\ldots, d$, and $\mu_R<1$, let $P_{\II}(\zz)\in \II$, and let $f$ be
\begin{equation}\label{eq:dectype0}
    f=\mu_Rf^R+(1-\mu_R)f_{\II},
\end{equation}
where $f^R$ is  the type-0 pmf of $R$ and  $f_{\II}\in \mathcal{H}^{-1}[P_{\II}(\zz)]$. Then $f\in \FFF_d(\pp)$.
Obviously, by construction $f$ is a pmf. We have
\begin{equation}
    \mathcal{H}(f)=\mu_R \mathcal{H}(f^R)+(1-\mu_R)\mathcal{H}(f_{\II})=\mu_R \tilde{R}(\zz)+(1-\mu_R)\tilde{P}_{\II}(\zz),
    \end{equation}
    where $\tilde{P}_{\II}(\zz)\in \II$. Since $\tilde{R}(\zz)=R(\zz)/\mu_R$, $\mathcal{H}(f)$ has remainder $R(\zz)$, which implies $f\in \FFF_d(\pp)$.
\end{remark}

We can therefore build many pmfs in any given Fr\'echet class with $\pp$ such that $\mu_R<1$.
The case $\mu_R=1$ is a limit case where the only pmf we find in $\mathcal{H}^{-1}(R(\zz))$ is the type-0 pmf.

If $\mu_R\leq1$, a remainder $R(\zz)$ can be used to construct extreme points. Since the basis of the quotient space is $L=\{1, z_1,\ldots, z_{d-1}\}$, we already noticed that $R(\zz)=\sum_{j=0}^{d-1}a_j^Rz_j$. Notice that, since $R(\cc_d)=\sum_{j=0}^{d-1}a_j^R=1-2p_d$, if $\mu_R=1$ and all the coefficients $a_j^R$ had the same sign, we would have $p_d\in\{0,1\}$; therefore, if $\mu_R=1$ and $\pp\in(0,1)^d$, at least one coefficient is positive and at least one is negative.
\begin{proposition}\label{prop:typ-0R}
Let $R(\zz)=\sum_{j=0}^{d-1}a_j^Rz_j$, $\mu_R\leq 1$ and $R(\cc_j)=1-2p_j$, $j=1,\ldots, d$,  with $\pp\in(0,1)^d$. Then its type-0 pmf $f^R$ is an extreme point of its Fr\'echet class $\FFF_d(\yy)$, where $y_j=\frac{2p_j-1+\mu_R}{2\mu_R}$, $j=1,\ldots, d$.

\end{proposition}
\begin{proof}
    Let $A=\{\operatorname{sign}(a_j^R)z_j:\ a_j^R\neq0,\ j=0,\ldots, d-1\}$ and let $H_A$ be the submatrix of $H$ with the columns corresponding to $A$. By construction\,
    \[
\operatorname{rank}(H_A)=n,
\]
where $n=|A|$, since the columns of $H$ labeled by $1,z_1,\ldots,z_{d-1}$ are linearly independent. Let now $f^R$ be the type-0 pmf of $R(\zz)$. By Proposition \ref{cor:inverseMap}, $f^R\in \FFF_d(\yy)$, where $y_j=\frac{2p_j-1+\mu_R}{2\mu_R}$, $j=1,\ldots, d$. By Algorithm 1, the support $S_R$ of $f^R$ consists of the points corresponding to the monomials in $A$, and therefore $H_{S_R}=H_A$. The thesis follows from Corollary \ref{cor:extr}.
\end{proof}
Let $H_L$ be the $d\times d$ submatrix of $H$ whose columns are labeled by the monomials in $L$. To find a pmf in a given Fr\'echet class, we look for the unique solution $\boldsymbol{a}^R$ of
\[
H_L\boldsymbol{a}^R
=\boldsymbol{1}-2\boldsymbol{p}.
\]
Let now $A\subseteq L$ be the set of monomials corresponding to the non-zero components of $\boldsymbol{a}^R$ and let $H_A$ be the matrix obtained from
the corresponding columns of $H_L$ by multiplying its $j$-th column by
$\operatorname{sign}(a_j^R)$.
By construction, $H_A$ has $n$ columns, where
$n$ is the number of nonzero components of
$\boldsymbol{a}^R$. Then
\[
\operatorname{rank}(H_A)=n.
\]
Therefore, if $\sum_{j=0}^{d-1} |a_j^R|=1$, the type-0 pmf is an extreme point of $\FFF_d(\pp)$ (Proposition~\ref{prop:typ-0R} with $\yy=\pp$).
\begin{proposition}\label{kergen}
Let $\pp\in (0,1)^d$ and let $R(\zz)$ be such that $R(\cc_j)=1-2p_j$, $j=1,\ldots,d$. If $\mu_R=1$, the type-0 pmf $f^R\in \FFF_d(\pp)$ is an extreme point.  Let $\mu_R<1$  and let $g\in \mathcal{B}_K$ be supported on an antipodal pair $\{\xx,\boldsymbol{1}-\xx\}$ such that $\xx$ belongs to the support of $f^R$ (i.e., $\xx$ corresponds to a signed monomial of $R(\zz)$). Then
 \[f=\mu_Rf^R+(1-\mu_R)g\]
  is an extreme point of $\FFF_d(\pp)$.
\end{proposition}
\begin{proof}
    The case $\mu_R=1$ follows from Proposition \ref{prop:typ-0R}. Let $\mu_R<1$.
   By construction,  $f\in \FFF_d(\pp)$.
     Let $S$ be the support of $f^R$ and $n=|S|$. Since $g$ is supported on $\{\xx,\boldsymbol{1}-\xx\}$, $\xx\in S$ and, $f^R$ being type-0, $\boldsymbol{1}-\xx\notin S$, the support $S_f$ of $f$ has $n+1$ elements and the corresponding submatrix of $H$ is $H_S^j$ in Lemma \ref{lemma:adpal}, where $h_j$ is the column corresponding to $\xx$. Since $\rank(H_S)=n$ (see the proof of Proposition~\ref{prop:typ-0R}), by Lemma \ref{lemma:adpal} we have $\rank (\widetilde{H}^j_S)=n+1=|S_f|$.
The assertion follows from Proposition \ref{prop:criterion}.
\end{proof}

\begin{remark}
The map $\mathcal{H}$ transforms the pmf $\ff \in \FFF_d(p_1,\ldots,p_d)$ into the polynomial $P_f$. If the remainder $R_f$ of $P_f$ satisfies $\mu_{R_f}<1$, then, according to Proposition \ref{kergen}, we can build $n_{R_f}$ extreme pmfs of $\FFF_d(p_1,\ldots,p_d)$, where $n_{R_f}$ is the number of non-zero coefficients of $R_f(\zz)$.
\end{remark}
The following Proposition \ref{prop:raisfund} is proved with arguments similar to those used in the proof of Proposition \ref{kergen}.
\begin{proposition}\label{prop:raisfund}
Let $R(\zz)=\sum_{j=0}^{d-1}a_j^Rz_j$ satisfy $R(\cc_j)=1-2p_j$, $j=1,\ldots,d$, with $\mu_R<1$, let $2\le n\le d-1$, and let $P(\zz)=R(\zz)+F_{i_1,\ldots, i_n}(\zz)$. Then the type-0 pmf $f^P$ is an extreme point of its Fr\'echet class. If, in addition, $a_0^R\geq 0$ and $a_{i_k}^R\leq0$, $k=1,\ldots,n$, then $f=\mu_Rf^R+(1-\mu_R)\ff_n$, where $\ff_n$ is the type-0 pmf of $F_{i_1,\ldots, i_n}(\zz)$, is an extreme point of $\FFF_d(\pp)$.
\end{proposition}
\begin{proof}
Let $\pi(\zz)=z_{i_1}\cdots z_{i_n}$ and denote by $h(m)$ the column of $H$ labeled by the signed monomial $m$. Since $|a_j^R|<1$ for every $j$, the coefficients of $P(\zz)$ are $a_0^R+n-1>0$ (for $1$), $a_{i_k}^R-1<0$ (for $z_{i_k}$), $a_j^R$ (for the other $z_j$) and $1$ (for $\pi$). Hence the signed monomials of $P(\zz)$ are an independent family $\mathcal{A}\subseteq\{\pm1,\pm z_1,\ldots,\pm z_{d-1}\}$ containing $1,-z_{i_1},\ldots,-z_{i_n}$, plus $\pi$. Let $S$ be the support of $f^P$. Then $\rank(H_S)=|S|-1$ and, up to a multiplicative constant, the only linear relation among the columns of $H_S$ is
\[
h(\pi)+\sum_{k=1}^n h(-z_{i_k})+(n-1)\,h(1)=\boldsymbol{0},
\]
whose coefficients sum to $2n\neq0$. Therefore there is no nonzero $\boldsymbol{\lambda}$ with $H_S\boldsymbol{\lambda}=\boldsymbol{0}$ and $\one_S^\top\boldsymbol{\lambda}=0$, i.e., $\rank(\widetilde H_S)=|S|$, and $f^P$ is an extreme point by Proposition~\ref{prop:criterion}. As for $f$, it belongs to $\FFF_d(\pp)$ by Corollary~\ref{cor:fpius}, since $\ff_n\in\mathcal{S}$. The support of $\ff_n$ is labeled by $1,-z_{i_1},\ldots,-z_{i_n},\pi$ and, under the additional sign conditions, the support of $f^R$ is labeled by signed monomials of $\{\pm1,\pm z_1,\ldots,\pm z_{d-1}\}$ whose signs agree with those of $1,-z_{i_1},\ldots,-z_{i_n}$. Hence the support of $f$ is labeled by an independent family containing $1,-z_{i_1},\ldots,-z_{i_n}$, plus $\pi$, and the same argument applies.
\end{proof}
We now discuss the case $\mu_R>1$.

{\bf Case $\mu_R> 1$.} If $\mu_R>1$, $\mathcal{H}^{-1}(R(\zz))=\emptyset$, but $\mathcal{H}_{\II}^{-1}(R(\zz))\neq \emptyset.$ We need a polynomial playing the role of the remainder in this case. We construct the polynomial starting from an extreme point that exists in any Fr\'echet class, the upper Fr\'echet bound $\rr_{\star}$; this approach can also be used in the previous case $\mu_R\leq 1.$

The pmf of the upper Fr\'echet bound (ufb) is given by
\begin{equation}\label{eq:ufb}
r_\star(\xx)=\begin{cases}
&(\min_{i:x_i=1}p_i-\max_{j:x_j=0}p_j)_+,\qquad \xx\neq\boldsymbol{0}, \boldsymbol{1}, \\
&1-\max_{i=1,\ldots,d}p_i,\qquad \xx=\boldsymbol{0},\\
&\min_{i=1,\ldots,d}p_i,\qquad\xx=\boldsymbol{1}.
\end{cases}
\end{equation}
The above pmf has support on at most $d+1$ points, exactly $d+1$ points if the means $p_i$ are all different.
Furthermore,  at least one of the following holds: $r_\star(\xx)=0$ or $r_\star(\boldsymbol{1}-\xx)=0$, for any $\xx\neq \boldsymbol{0}, \boldsymbol{1}$. Let $\mathcal{H}(\rr_\star)=P_\star(\zz)$.
Without loss of generality, let us assume $p_1\leq p_2\leq\ldots\leq p_d$. We have

\begin{equation}
    P_\star(\zz)=1-p_1-p_d-\sum_{k=1}^{d-1}(p_{k+1}-p_k)z_1\cdots z_k.
\end{equation}
The support of $r_\star$ is contained in the set of vertices of the hypercube labeled by $-1$, $-z_1$, $-z_1z_2$, $\ldots$, $-z_1\cdots z_{d-1}$, $1$. These $d+1$ columns of $H$ are affinely independent, since the difference between two consecutive columns is twice a vector of the canonical basis of $\RR^d$. Therefore $\rank(\widetilde H_T)=|T|$, where $T=\supp(r_\star)$, and, by Proposition~\ref{prop:criterion}, $r_\star$ is an extreme point of $\FFF_d(\pp)$. As already discussed for the remainder, by Proposition \ref{cor:inverseMap} we have
\begin{equation}\label{eq:starclass}
			\HHH^{-1}(P_\star(\zz)) = \big\{f\in \FFF_d: f = \mu_\star f_\star + (1-\mu_\star) g\text{, with } g \in \BP\big\},
		\end{equation}
where $f_{\star}$ is the type-0 pmf of $P_{\star}(\zz)$ and $\mu_\star=\mu_{P_\star}$, and, by Proposition \ref{cor:inverseMap}, $\HHH^{-1}(P_\star(\zz))\subseteq \FFF_d(\pp)$. Corollary \ref{cor:fpius} implies that for any $s\in \mathcal{S}$
\begin{equation*}
    f=\mu_\star f_\star+(1-\mu_\star)s\in \FFF_d(\pp);
\end{equation*}
therefore, the upper Fr\'echet bound can be used to build pmfs in a given Fr\'echet class $\FFF_d(\pp)$.
The above results provide a method for constructing extreme pmfs  even in
high dimensions. For example, when $d=1000$, it yields
an extreme pmf supported on at most $1001$ points. In Section \ref{sec:geom} we propose a geometric approach to build extreme points, which is particularly effective for $\mu_R>1$, and can therefore be considered complementary to the algebraic one.
\subsection{The Fr\'echet class $\FFF_d(p)$}\label{Sec:Comparison p}
An  algebraic representation based on a map of pmfs in $\FFF_d$ to the polynomial ring $\mathbb{Q}[\zz]$ has been introduced in \cite{fontana2024high}. The authors introduced a map $\mathcal{H}_p$ between $\FFF_d(p)$ and $\QQ[\zz]$ for any $p\leq 1/2$; this hypothesis is obviously not restrictive. Before discussing the class $\FFF_d(p)$ in our setting, we recall their construction and relate it to ours.
  Since  $p\in \QQ$, let  $p=s/t$  with $2s\leq t$.
 Let $D=2^d$ and let us consider the row vectors $\mm_+(\zz)=(m_1(\zz),\ldots, m_{D/2}(\zz)):=\zz_{d-1}\otimes\cdots\otimes \zz_1$, where $\zz_i=(1,z_i)$, and $\mm_-(\zz)=(-m_{D/2}(\zz)+\frac{2s-t}{s},\ldots, -m_1(\zz)+\frac{2s-t}{s})$, and finally let $\mm(\zz)=(\mm_+(\zz), \mm_-(\zz))$ be the row vector obtained by concatenating $\mm_+(\zz)$ and  $\mm_-(\zz)$.

In \cite{fontana2024high}, the authors  define the map $\mathcal{H}_p$ from $\FFF_d(p)$ to the polynomial ring with rational coefficients $\mathbb{Q}[\zz]$ as
\begin{equation}\label{Eh:p}
\begin{split}
&\mathcal{H}_p: \FFF_d(p)\rightarrow \QQ[\zz]\\
&\mathcal{H}_p:f\mapsto P_f(p;\zz)=\mm(\zz) \ff.
\end{split}
\end{equation}
It is straightforward to notice that the map $\mathcal{H}$ restricted to $\FFF_d(1/2)$ coincides with the map $\mathcal{H}_{1/2}.$
Furthermore, for any $f\in\FFF_d(p)$,
\begin{equation}
    \mathcal{H}_p(\ff)=\mathcal{H}(\ff)+2p-1.
\end{equation}
As a consequence,  if $f\in \FFF_d(p)$, then $\mathcal{H}_p(f)\in \II.$ Furthermore, by Lemma \ref{prop:resto1}, $R_{f}(\zz)=1-2p$. Conversely, if $\mathcal{H}(f)=P_{f}(\zz)$ has  remainder $R_{f}(\zz)=1-2p$, then $f\in \mathcal{H}^{-1}_{\II}(R(\zz))=\FFF_d(p).$
This means that, given any $f\in \FFF_d$, we find $P_{f}(\zz)$, compute the remainder and, if $R_{f}(\zz)=v$ is a constant,  we have $f\in \FFF_d(p)$ with $p=\frac{1-v}{2}.$
In \cite{fontana2024high} the authors found the basis $\mathcal{B}^p_K$ of the kernel $\ker(\mathcal{H}_p)$, that is,
\begin{equation*}
\begin{split}
\mathcal{B}^p_K&=\{(1-p,0,\ldots, 0,p); (1-2p,p,0,\ldots,0,p,0); (1-2p,0,p,0,\ldots,0,p,0,0);\\
&\ldots; (1-2p,0,\ldots, 0,p,p,0\ldots,0)\}.
\end{split}
\end{equation*}
\begin{proposition}\label{prop:Rker}
    The elements $b$  of the basis $\mathcal{B}_K^p$ of $\ker(\mathcal{H}_p)$, $p<1/2$, are the extreme points of $\mathcal{H}^{-1}(R(\zz))$, where $R(\zz)=1-2p$, and have the following decomposition:
    \begin{equation}
        b=(1-2p)\delta_{\boldsymbol{0}}+2p\,g,\qquad g\in \mathcal{B}_K,\quad
    \end{equation}
    where $\delta_{\boldsymbol{0}}$ is the pmf with all the mass at $\boldsymbol{0}\in \RR^d.$
  \end{proposition}
\begin{proof}
The type-0 pmf of $R(\zz)=1-2p$ is $\delta_{\boldsymbol{0}}$ and $\mu_R=1-2p$. By Proposition~\ref{cor:inverseMap}, $\mathcal{H}^{-1}(R(\zz))=\{(1-2p)\delta_{\boldsymbol{0}}+2p\,g:\ g\in\BP\}$, which is the image of $\BP$ under an injective affine map; therefore its extreme points are $(1-2p)\delta_{\boldsymbol{0}}+2p\,g$, $g\in\mathcal{B}_K$. A direct computation shows that these are the elements of $\mathcal{B}_K^p$.
\end{proof}
Notice that the type-0 pmf of $R(\zz)=1-2p$, $p<1/2$, is the Dirac delta $\delta_{\boldsymbol{0}}$. Let
\[f=(1-2p)\delta_{\boldsymbol{0}}+2p s,\]
where $s\in \mathcal{S}$; by Corollary \ref{cor:fpius}, we have  $f\in \FFF_d(p)$.

\begin{remark}
Proposition \ref{prop:Rker} provides a nice interpretation of $\mathcal{H}^{-1}(R(\zz))$: indeed, these sets can be seen as the generalization to $\FFF_d(p)$ of the palindromic distributions in $\BS$ (see \cite{muttipalindromic}). Therefore, the classes $\mathcal{H}^{-1}(R(\zz))$ with $R(\cc_j)=1-2p_j$ such that $\mu_R\leq 1$ can be interpreted as the generalization of the palindromic distributions to $\FFF_d(\pp)$. In this case, using Proposition \ref{kergen}, we can build the extreme points of $\mathcal{H}^{-1}(R(\zz))$. Extending this generalization to   Fr\'echet classes with $\pp$ such that $\mu_R>1$ is not straightforward.
\end{remark}

\subsection{Geometric approach}\label{sec:geom}
This section provides a complementary geometric approach to construct extreme points.
We start by considering a simple
example in dimension $d=2$.
\begin{example}
If $X_1$ and $X_2$ are independent Bernoulli
random variables with parameters $p_1=0.2$
and $p_2=0.3$, respectively, their joint pmf
$\ff_I$, with the first coordinate varying
fastest, is
\[
\ff_I=(0.56,0.14,0.24,0.06).
\]
From \eqref{eq:constraintsH} and  \eqref{eq:H} it follows that
\[
H\ff_I=\vv=\boldsymbol{1}-2\pp=(0.6,0.4)^\top,
\]
where,
for $d=2$, the matrix $H$ is
\[
H=
\begin{pNiceMatrix}[first-row]
1 & z_1 & -z_1 & -1\\
1&-1&1&-1\\
1&1&-1&-1
\end{pNiceMatrix}.
\]
It follows that the pmf $\ff_I$ provides
a convex representation of the point
$\vv=(0.6,0.4)^\top$ in the square $[-1,1]^2$.
Recalling the labels associated with the
columns of $H$, the expression $H\ff_I$
corresponds to the polynomial $\mathcal{H}(\ff_I)$:
\[
\begin{aligned}
P_I(z_1)
&=0.56+0.14z_1-0.24z_1-0.06=0.50-0.10z_1.
\end{aligned}
\]
From the geometric point of view, the
absolute values of the coefficients of
$P_I$ are the coordinates of $\vv$ with
respect to the basis of $\mathbb{R}^2$
consisting of the vectors
\[
\boldsymbol{1}=(1,1)^\top,\qquad \boldsymbol{-z}_1=(1,-1)^\top.
\]
Indeed,
\[
\vv=0.50\,\boldsymbol{1}+0.10\,(\boldsymbol{-z}_1).
\]
Moreover, the sum of the absolute values
of the coefficients of $P_I$ is
$
\mu_{P_I}=0.50+0.10=0.60<1.
$
Geometrically, this implies that $\vv$
belongs to the interior of the
cross-polytope
\[
C_2=\operatorname{conv}\{\boldsymbol{\pm1},\boldsymbol{\pm z}_1\},
\]
which, in dimension $d=2$, coincides with the square $[-1,1]^2$.
More precisely, $\vv$ belongs to exactly
two of the four simplices of the
antipodal family, namely
\[
\operatorname{conv}\{1,-z_1,-1\}
\quad\text{and}\quad
\operatorname{conv}\{1,-z_1,z_1\}.
\]
Thus, the condition $\mu_{P_I}<1$
provides a direct connection between
the algebraic representation and the
geometric location of $\vv$.
\end{example}
We assume, without loss of generality,
\[
0<p_1\leq\cdots\leq p_d<1.
\]
Consequently,
\[
1>v_1\geq\cdots\geq v_d>-1,
\]
which implies that $\vv$ belongs to the staircase
simplex $S_{\star}$ defined as
\[
S_{\star}
=
\left\{
\xx\in[-1,1]^d:
x_1\geq x_2\geq\cdots\geq x_d
\right\}.
\]
Using the monomial labeling of the vertices
of the hypercube, the staircase simplex
can equivalently be written as
\[
S_{\star}
=
\operatorname{conv}
\{-1,-z_1,-z_1z_2,\ldots,
-z_1z_2\cdots z_{d-1},1\}.
\]
It is easy to verify that the upper Fr\'echet bound $r_\star$, as defined in \eqref{eq:ufb}, is supported on the vertices of the staircase simplex.
The extreme pmf $r_\star$  can also be used
to generate an entire class of pmfs, as shown in
\eqref{eq:starclass}.
\begin{proposition}\label{prop:classstaircase}
Let $\mu_\star$ be the sum of the absolute values of the coefficients of $P_\star(\zz)=\mathcal{H}(r_\star)$, so that $\HHH^{-1}(P_\star(\zz)) = \{f\in \FFF_d: f = \mu_\star f_\star + (1-\mu_\star) g, \ g \in \BP\}$, see \eqref{eq:starclass}. Then $\mu_\star=\|\vv\|_\infty.$
\end{proposition}
\begin{proof}
The extreme pmf $r_\star$ is supported on the vertices of the staircase
simplex labeled by
\[
-1,\,-z_1,\,-z_1z_2,\ldots,
-z_1z_2\cdots z_{d-1},\,1.
\]
The corresponding polynomial $P_\star(\zz)=\mathcal{H}(r_\star)$ is
\[
P_\star(\zz)
=1-p_1-p_d
-\sum_{k=1}^{d-1}
(p_{k+1}-p_k)z_1\cdots z_k.
\]
The sum of the absolute values of the
coefficients of $P_\star(\zz)$ is
\[
\begin{aligned}
\mu_\star
&=|1-p_1-p_d|
+\sum_{k=1}^{d-1}(p_{k+1}-p_k)\\
&=|1-p_1-p_d|+p_d-p_1\\
&=\max\{|1-2p_1|,|1-2p_d|\}\\
&=\|\vv\|_\infty,
\end{aligned}
\]
where the second equality follows from
the telescoping sum and the ordering
$p_1\leq\cdots\leq p_d$.

Equivalently,
\[
\mu_\star=
\begin{cases}
1-2p_1, & \text{if }p_1+p_d\leq1,\\[4pt]
2p_d-1, & \text{if }p_1+p_d\geq1.
\end{cases}
\]
Thus, $\mu_\star$ depends only on the
smallest and largest probabilities,
$p_1$ and $p_d$, and not on the
intermediate probabilities.
\end{proof}
We now further study the connection with the algebraic approach. Given $\ff \in \FFF_d(p_1,\ldots,p_d)$, we build the polynomial $P_f=\mathcal{H}(\ff)$. Using the division algorithm, we write $P_f(\zz)=P_{\II}(\zz)+R_f(\zz)$, where $P_{\II}$ belongs to the ideal $\II$ and $R_f(\zz)=a_0+a_1 z_1+\cdots+a_{d-1}z_{d-1}$ is the remainder. We observed that the remainder is unique given $\pp=(p_1,\ldots,p_d)$ and that its coefficients $a_0,a_1,\ldots,a_{d-1}$ can be determined by the set of equations $R_f(\cc_i)=1-2p_i$, where $\cc_i \in \mathcal{P}$, $i=1,\ldots,d$.

Let $\mu_{R}$ denote the sum of the absolute
values of the coefficients of the remainder.
If $\mu_{R}<1$, a type-0 pmf can be
constructed from $R_f$ and used to generate
extreme pmfs. If $\mu_{R}=1$, there is only one pmf associated with the polynomial $R$: it is the corresponding type-0 pmf $\ff^R$, which satisfies $\mathcal{H}(\ff^R)=R$. Finally, if $\mu_{R}>1$, there is no pmf $\ff$ such that $\mathcal{H}(\ff)=R$. We can build a type-0 pmf $\ff^R$, but $\ff^R$ cannot be used to build a pmf as $\mu_{R}\ff^{R}+(1-\mu_{R})s$, and an alternative approach is needed.

We consider two examples that show the two possibilities.

\begin{example}
\label{ex:algok}
We work in dimension $d=3$. Consider first the class $\FFF_3(0.2,0.3,0.4)$, whose upper Fr\'echet bound is $r^1_\star=(0.6,0,0,0,0.1,0,0.1,0.2)$, and then the class $\FFF_3(0.05,0.1,0.9)$, whose upper Fr\'echet bound is $r^2_\star=(0.1,0,0,0,0.8,0,0.05,0.05)$.
The two cases illustrate two different
situations.

Consider first the polynomial
$P^{1}_\star(z_1,z_2)$ corresponding to the
extreme pmf $r_\star^1$:
\[
P^{1}_\star(z_1,z_2)
=0.4-0.1z_1-0.1z_1z_2.
\]
The corresponding type-0 pmf is
\[
\begin{aligned}
f^{P^{1}_\star}
&=\left(
\frac{4}{6},0,0,0,
\frac{1}{6},0,\frac{1}{6},0
\right).
\end{aligned}
\]
Since  $\{1, -z_1, -z_1z_2\}$ are independent monomials, $f^{P^{1}_\star}$ is an extreme point and, by the same argument used in the proof of Proposition \ref{kergen}, it
can be used to generate a set of other extreme points.
Dividing $P^{1}_\star$ by the ideal $\II$,
we obtain the remainder
\[
R^{1}_\star(z_1,z_2)
=0.5-0.2z_1-0.1z_2.
\]
The sum of the absolute values of its
coefficients is
$\mu_{R^{1}_\star}=0.8<1.
$
The corresponding type-0 pmf is
\[
\begin{aligned}
f^{R^{1}_\star}
&=\left(
\frac{5}{8},0,0,0,0,
\frac{1}{8},\frac{2}{8},0
\right).
\end{aligned}
\]
By Proposition \ref{kergen}, $f^{R^{1}_\star}$
can also be used to generate a set of extreme points.

Now consider the polynomial $P^{2}_\star$
corresponding to $r^2_\star$:
\[
P^{2}_\star(z_1,z_2)
=0.05-0.05z_1-0.8z_1z_2.
\]
The corresponding type-0 pmf is
\[
\begin{aligned}
f^{P^{2}_\star}
&=\left(
\frac{1}{18},0,0,0,
\frac{8}{9},0,\frac{1}{18},0
\right).
\end{aligned}
\]
As for $f^{P^{1}_\star}$, the pmf $f^{P^{2}_\star}$
can be used to generate a set of extreme points.
Dividing $P^{2}_\star$ by the ideal $\II$,
we obtain the remainder
\[
R^{2}_\star(z_1,z_2)
=0.85-0.85z_1-0.8z_2.
\]
In this case, the sum of the absolute
values of its coefficients is
\[
\mu_{R^{2}_\star}=0.85+0.85+0.8=2.5>1.
\]
Therefore, we have $\mathcal{H}^{-1}(R^2_\star(\zz))=\emptyset$, and the type-0 pmf of $R^2_\star$ cannot be used to construct pmfs in $\FFF_3(0.05,0.1,0.9)$.
\end{example}
The difference between
the two cases in Example \ref{ex:algok} can be explained
geometrically in terms of
$d$-dimensional simplices.
In general, we have observed that the non-restrictive assumption
\[
0<p_1\leq\cdots\leq p_d<1
\]
implies
\[
1>v_1\geq\cdots\geq v_d>-1,
\]
where $\vv=\boldsymbol{1}-2\pp$.
Consequently, $\vv$ belongs to the staircase
simplex $S_\star$.
In particular, in both cases, the points
$\vv_{1}=(0.6, 0.4, 0.2)$ and
$\vv_{2}=(0.9,0.8,-0.8)$ belong to the
staircase simplex
\[
\operatorname{conv}
\{-1,-z_1,-z_1z_2,1\}.
\]
However, their membership in the family
of simplices
\[
\operatorname{conv}\{a_0,a_1,a_2,w\},
\]
where
\[
a_0=\pm1,\qquad
a_1=\pm z_1,\qquad
a_2=\pm z_2,\qquad
w=-a_k,\quad k\in\{0,1,2\},
\]
is different.
For the first case,
$\vv_{1}$ belongs
to each of the three simplices
\[
\operatorname{conv}
\{1,-z_1,-z_2,w\},
\qquad w\in\{-1,z_1,z_2\}.
\]
In contrast, for the second case,
$\vv_2$ does not
belong to any simplex of the form
\[
\operatorname{conv}\{a_0,a_1,a_2,w\},
\]
where
\[
a_0=\pm1,\qquad
a_1=\pm z_1,\qquad
a_2=\pm z_2,
\qquad
w\in\{-a_0,-a_1,-a_2\}.
\]
Proposition~\ref{prop:lostp} characterizes the vectors
$\pp$ for which $\vv=\duep$ does not belong to any
simplex of this antipodal family, where the latter consists of simplices
formed by selecting one vertex from each of the $d$ antipodal pairs
$(1,-1),(z_1,-z_1),\ldots, (z_{d-1},-z_{d-1})$ and adding the antipodal vertex of
one of the selected vertices.
\begin{proposition} \label{prop:lostp}
Let $d\geq 3$ and let
$
0<p_1\leq p_2\leq\cdots\leq p_d<1.
$
Set
$
\vv=(1-2p_1,\ldots,1-2p_d)^\top
$
and consider the family of simplices
\[
S_{k,\varepsilon}
=
\operatorname{conv}
\left\{
\varepsilon_0 z_0,\,
\varepsilon_1 z_1,\ldots,
\varepsilon_{d-1}z_{d-1},\,
-\varepsilon_k z_k
\right\},
\]
where $z_0=1$, $k\in\{0,\ldots,d-1\}$,
and $\varepsilon_i\in\{-1,1\}$.
Then $\vv$ does not belong to any simplex
$S_{k,\varepsilon}$ if and only if
\[
\sum_{i=1}^{d-1}p_i<(d-2)p_d.
\]
\end{proposition}

\begin{proof}
Let
\[
C_d=\operatorname{conv}
\{\pm1,\pm z_1,\ldots,\pm z_{d-1}\}
\]
be the convex hull of the $2d$ vertices consisting of the $d$ antipodal pairs.  In our case, the antipodal pairs are $(1,-1), (z_1,-z_1),\ldots,(z_{d-1},-z_{d-1})$.
Since the columns of $H$ labeled by $1,z_1,\ldots,z_{d-1}$ form a basis
of $\mathbb R^d$, $C_d$ is a
$d$-dimensional cross-polytope, where a cross-polytope is a polytope that is affinely equivalent to the convex hull of the $2d$ points $\pm e_1,\ldots,\pm e_d$, with $e_1,\ldots,e_d$ denoting the standard basis vectors of $\mathbb R^d$.
Moreover,
\[
C_d=\bigcup_{k,\varepsilon}S_{k,\varepsilon}.
\]
Indeed, each simplex $S_{k,\varepsilon}$ is
contained in $C_d$. Conversely, every
point in $C_d$ can be represented using
the signed basis vectors, with any
remaining convex weight assigned to an
antipodal pair.
Write
\[
\vv=c_0 1+\sum_{i=1}^{d-1}c_i z_i.
\]
With the adopted monomial representation,
\[
c_i=p_i-p_d,\qquad i=1,\ldots,d-1,
\]
and
\[
c_0=
1+(d-3)p_d-\sum_{i=1}^{d-1}p_i.
\]
Since $C_d$ is a cross-polytope,
\[
\vv\in C_d
\quad\Longleftrightarrow\quad
|c_0|+\sum_{i=1}^{d-1}|c_i|\leq 1.
\]
By the ordering of the $p_i$,
\[
\sum_{i=1}^{d-1}|c_i|
=(d-1)p_d-\sum_{i=1}^{d-1}p_i.
\]
Consequently,
\[
\begin{aligned}
\vv\in C_d
\quad\Longleftrightarrow\quad&
\left|
1+(d-3)p_d-\sum_{i=1}^{d-1}p_i
\right|\\
&+(d-1)p_d-\sum_{i=1}^{d-1}p_i
\leq 1.
\end{aligned}
\]
Since $p_d<1$, this inequality is
equivalent to
\[
\sum_{i=1}^{d-1}p_i\geq(d-2)p_d.
\]
To see this, set $s=\sum_{i=1}^{d-1}p_i$
and $t=p_d$. If $1+(d-3)t-s\geq0$,
the inequality reduces to
$s\geq(d-2)t$.
Otherwise, it reduces to $t\leq1$,
which holds by assumption. Moreover,
in the latter case,
\[
s>1+(d-3)t>(d-2)t,
\]
where the last inequality follows from
$t<1$. Hence, in both cases, the
original inequality is equivalent to
\[
\sum_{i=1}^{d-1}p_i\geq(d-2)p_d.
\]
Therefore,
\[
\vv\notin\bigcup_{k,\varepsilon}S_{k,\varepsilon}
\quad\Longleftrightarrow\quad
\sum_{i=1}^{d-1}p_i<(d-2)p_d,
\]
which completes the proof.
\end{proof}

\begin{remark}
In particular, for $d=3$, $d=4$, and $d=100$,
the condition for $\vv$ not to belong to any
simplex $S_{k,\varepsilon}$ becomes, respectively,
\[
\begin{aligned}
d=3:\quad
&p_1+p_2<p_3,\\[4pt]
d=4:\quad
&p_1+p_2+p_3<2p_4,\\[4pt]
d=100:\quad
&\sum_{i=1}^{99}p_i<98p_{100}.
\end{aligned}
\]
Notice that, for any $d\geq 3$, if all the
probabilities are equal, that is,
$p_1=\cdots=p_d=p$ with $0<p<1$, then
\[
\sum_{i=1}^{d-1}p_i=(d-1)p>(d-2)p_d.
\]
Hence, $\vv$ belongs to at least one simplex
$S_{k,\varepsilon}$.
Indeed, in this case,
\[
\vv=({1}-2p)\,\boldsymbol{1}=(1-p)\,\boldsymbol{1}+p\,(\boldsymbol{-1}),
\]
so that $\vv$ lies on the line segment joining
the antipodal vertices $1$ and $-1$.
Consequently, $\vv$ belongs to every simplex
of the family containing this antipodal pair.
\end{remark}

\subsection{A Walk Through Polynomial Bases}\label{sec:walk}

In this section we show that, combining the algebraic and the geometrical approaches, we can easily change the basis of the vector quotient space $\mathbb{Q}[\zz]/\II$ and, starting from the remainder in the canonical basis,  explore a number of extreme points in a given Fr\'echet class.
We have shown that the staircase simplex always
contains $\vv$, whereas the cross-polytope
\[
C_d=\operatorname{conv}
\{\pm1,\pm z_1,\ldots,\pm z_{d-1}\}
\]
contains $\vv$ if and only if $\pp$ satisfies
\[
\sum_{i=1}^{d-1}p_i\geq(d-2)p_d.
\]
We also know that each non-degenerate simplex
(that is, a simplex whose vertices are
affinely independent) containing $\vv$
provides an extreme pmf.
Determining all simplices containing $\vv$
is beyond the scope of this work.
However, we can explore a sequence of
simplices in $[-1,1]^d$ and determine
which of them contain $\vv$.
We start with the basis
\[
\mathcal B_1=\{1,z_1,\ldots,z_{d-1}\}
\]
and determine the coefficients of
\[
R_1(\zz)=a_0^{(1)}
+\sum_{k=1}^{d-1}a_k^{(1)}z_k
\]
by solving
\[
R_1(\cc_j)=v_j,\qquad j=1,\ldots,d.
\]
We then compute
\[
\mu_1=\sum_{k=0}^{d-1}|a_k^{(1)}|.
\]

For each $i=2,\ldots,d-1$, we consider
the basis
\[
\mathcal B_i=
\{1,z_1,z_1z_2,\ldots,z_1\cdots z_i,
z_{i+1},\ldots,z_{d-1}\}.
\]
We determine the coefficients of the
corresponding polynomial
\[
R_i(\zz)=a_0^{(i)}
+\sum_{k=1}^{i}a_k^{(i)}z_1\cdots z_k
+\sum_{k=i+1}^{d-1}a_k^{(i)}z_k
\]
by imposing
\[
R_i(\cc_j)=v_j,\qquad j=1,\ldots,d,
\]
and compute $\mu_i$.
In this way, we obtain $d-1$ values
$\mu_1,\ldots,\mu_{d-1}$.
For each index $i$ such that $\mu_i<1$,
the point $\vv$ belongs to the interior
of the cross-polytope generated by the
signed elements of $\mathcal B_i$.
Consequently, we can construct an
extreme pmf supported on the vertices
of a simplex containing $\vv$.
Finally, we observe that
\[
\mu_{d-1}=\|\vv\|_\infty<1,
\]
as established in Proposition~\ref{prop:classstaircase}.
Thus, the last step always yields at least one extreme pmf, corresponding
to the staircase simplex.

\begin{example}{A walk in dimension $d=10$.}
\label{ex:walk10}
Consider $d=10$ and
\[
\pp=(0.09,0.10,0.12,0.16,0.20,
   0.25,0.26,0.30,0.31,0.32).
\]
The corresponding vector is
\[
\vv
=(0.82,0.80,0.76,0.68,0.60,
  0.50,0.48,0.40,0.38,0.36).
\]
To simplify the notation, let
\[
m_0(\zz)=1,\qquad
m_k(\zz)=\prod_{j=1}^k z_j,
\quad k=1,\ldots,9.
\]
We consider the sequence of nine bases
\[
\mathcal B_i=
\{m_0,m_1,\ldots,m_i,
z_{i+1},\ldots,z_9\},
\qquad i=1,\ldots,9.
\]
For each basis $\mathcal B_i$, we determine
the coefficients of the polynomial
\[
R_i(\zz)=
\sum_{k=0}^{i}a_k^{(i)}m_k(\zz)
+\sum_{k=i+1}^{9}a_k^{(i)}z_k
\]
by imposing
\[
R_i(\cc_j)=v_j,\qquad j=1,\ldots,10.
\]
We then compute
\[
\mu_i=\sum_{k=0}^{9}|a_k^{(i)}|.
\]
Table~\ref{tab:walk10} reports the
coefficients of the nine polynomials
and the corresponding values of $\mu_i$.
\begin{table}[htbp]
\centering
\scriptsize
\setlength{\tabcolsep}{3.5pt}
\begin{tabular}{c|rrrrrrrrrr|r}
\hline
$i$ & $a_0$ & $a_1$ & $a_2$ & $a_3$
& $a_4$ & $a_5$ & $a_6$ & $a_7$
& $a_8$ & $a_9$ & $\mu_i$\\
\hline
1 & 1.45 & -.23 & -.22 & -.20 & -.16
  & -.12 & -.07 & -.06 & -.02 & -.01 & 2.54\\
2 & 1.23 & -.01 & -.22 & -.20 & -.16
  & -.12 & -.07 & -.06 & -.02 & -.01 & 2.10\\
3 & 1.03 & -.01 & -.02 & -.20 & -.16
  & -.12 & -.07 & -.06 & -.02 & -.01 & 1.70\\
4 & .87 & -.01 & -.02 & -.04 & -.16
  & -.12 & -.07 & -.06 & -.02 & -.01 & 1.38\\
5 & .75 & -.01 & -.02 & -.04 & -.04
  & -.12 & -.07 & -.06 & -.02 & -.01 & 1.14\\
6 & .68 & -.01 & -.02 & -.04 & -.04
  & -.05 & -.07 & -.06 & -.02 & -.01 & 1.00\\
7 & .62 & -.01 & -.02 & -.04 & -.04
  & -.05 & -.01 & -.06 & -.02 & -.01 & .88\\
8 & .60 & -.01 & -.02 & -.04 & -.04
  & -.05 & -.01 & -.04 & -.02 & -.01 & .84\\
9 & .59 & -.01 & -.02 & -.04 & -.04
  & -.05 & -.01 & -.04 & -.01 & -.01 & .82\\
\hline
\end{tabular}
\caption{Coefficients of the polynomials
$R_i$ and corresponding values of $\mu_i$
for $d=10$.}
\label{tab:walk10}
\end{table}
We observe that $\mu_i$ decreases along
the sequence of bases, from $\mu_1=2.54$
to $\mu_9=0.82$.
In particular,
\[
\mu_i>1,\qquad i=1,\ldots,5,
\]
while
\[
\mu_6=1
\]
and
\[
\mu_i<1,\qquad i=7,8,9.
\]
Thus, the first five bases do not provide
a representation of $\vv$ in their
associated cross-polytopes.
At step $i=6$, the point $\vv$ lies on
the boundary of the corresponding
cross-polytope, whereas for $i=7,8,9$
it belongs to its interior.
At step $i=6$, we have $\mu_6=1$.
The corresponding polynomial is
\[
\begin{aligned}
R_6(\zz)={}&0.68-0.01z_1-0.02z_1z_2-0.04z_1z_2z_3-0.04z_1\cdots z_4\\
&-0.05z_1\cdots z_5-0.07z_1\cdots z_6-0.06z_7-0.02z_8-0.01z_9.
\end{aligned}
\]
Since the sum of the absolute values of
its coefficients is equal to one, we can
directly construct the pmf
\[
f(\xx)=
\begin{cases}
0.68 & \xx=(0000000000),\\
0.06 & \xx=(1111110111),\\
0.02 & \xx=(1111111011),\\
0.01 & \xx=(1111111101),\\
0.01 & \xx=(0111111111),\\
0.02 & \xx=(0011111111),\\
0.04 & \xx=(0001111111),\\
0.04 & \xx=(0000111111),\\
0.05 & \xx=(0000011111),\\
0.07 & \xx=(0000001111),\\
0    & \text{elsewhere}.
\end{cases}
\]
The resulting pmf has the prescribed
means $\pp.$
Moreover, its support consists of
$d=10$ points corresponding to linearly
independent columns of $H$.
Consequently, the pmf is extreme.
The last three bases
can be used to construct extreme pmfs
with support on $d+1=11$ affinely
independent vertices, by selecting
a suitable antipodal pair, as in Proposition \ref{kergen}.
Finally, the last basis corresponds to
the staircase construction, and $\mu_9=\|\vv\|_\infty=0.82,$
in agreement with
Proposition~\ref{prop:classstaircase}.
\end{example}

\section{Correlation structure}\label{sec:corr}

This section studies the statistical properties encoded by the polynomial representation. The first question we address is the correlation structure behind a given polynomial $P(\zz)\in \mathbb{Q}[\zz]$ such that $\mu_P<1$.

By Proposition  \ref{cor:inverseMap}, the pmfs  $f = \mu_P f^P + (1-\mu_P) g$, with $g \in \BP$, are all and only the pmfs with polynomial $P(\zz)$.
We begin by characterizing the correlation of $f$ in terms of the correlation of $f^P$ and $g$. Let $P(\zz)\in \mathbb{Q}[\zz]$ be such that $P(\cc_j)=1-2p_j$, $j=1,\ldots, d$.
Let $\XX$, $\XX^P$ and $\GG$ be random vectors with pmfs $f$, $f^P$, and $g$, respectively.
By Proposition \ref{cor:inverseMap},
we have
\[
\mathbb{E}[X_j]
=p_j,  \qquad\mathbb{E}[X^P_j]
=y_j ,
\]
where $y_j=\frac{2p_j-1+\mu_P}{2\mu_P}$, $j=1,\ldots, d.$
We also have
\[
M_X=\mu_PM_{X^P}+(1-\mu_P)M_{G},
\]
where $M_X=(m^X_{ij})_{ij}$, $M_{X^P}=(m^{X^P}_{ij})_{ij}$ and $M_{G}=(m^G_{ij})_{ij}$ are the matrix of second-order moments of $\XX$, $\XX^P$ and $\GG$, respectively.
By standard computations we find the covariance matrix $\Sigma_{\XX}$ of $\XX$:

\begin{equation}\label{eq:sigma}
\Sigma_X
=\mu_P\Sigma_{X^{P}}+(1-\mu_P)\Sigma_G
+\mu_P(1-\mu_P)
(\yy-\boldsymbol{\tfrac12})
(\yy-\boldsymbol{\tfrac12})^{\top},
\end{equation}
where

\[
\Sigma_X=M_X-\pp\pp^{\top},\qquad
\Sigma_{X^P}=M_{X^P}-\yy\yy^{\top},\qquad
\Sigma_G=M_G-\boldsymbol{\tfrac12}\boldsymbol{\tfrac12}^{\top}.
\]
The correlations are given by
\begin{equation}\label{eq:corr}
\rho_{ij}^X
=
\frac{
\mu_P\rho_{ij}^{X^P}{\sigma_i^{X^P}\sigma_j^{X^P}}
+\dfrac{1-\mu_P}{4}\rho_{ij}^G
+\mu_P(1-\mu_P)(y_i-1/2)(y_j-1/2)
}
{{\sigma_i^X\sigma_j^X}},
\end{equation}
where $\sigma_i^X$, $\sigma_i^{X^P}$, and $\sigma_i^{G}=1/2$ are the standard deviations of $X_i$, $X_i^P$ and $G_i$, respectively. Since   $\XX^P$ and  $\mu_P$ are fixed, $\rho_{ij}^X$ is an increasing function of $\rho_{ij}^G$.
Since the  maximal correlation for $g\in \BP$ is $\rho_{ij}^G=1$ and the minimal is $\rho_{ij}^G=-1$, the bounds of the correlation on $\mathcal{H}^{-1}(P(\zz))$ are attained for these values.
The width of the correlation range is given by
\begin{equation}
\Delta\rho_{ij}^X=\frac{1-\mu_P}{2{\sigma^X_i\sigma^X_j}};
\end{equation}
it depends only on $\mu_P$ and $\pp$; thus it depends only on the polynomial, since $\pp$ is given by the remainder, as proved in Proposition \ref{cor:inverseMap}. Notice that, for the limit case $\mu_P=1$, the range width is zero, and this is the case where $\mathcal{H}^{-1}(P(\zz))$ has only one point, the type-0 pmf. Notice that, by Lemma \ref{prop:inverseMap},  $\mathcal{H}^{-1}[P(\zz)]$ spans a wider correlation range,  since $\mu$ is not fixed and $\mu\in (0,1]$.

\begin{example}
    Let us consider the polynomial $P(\zz)=\frac{1}{9}(z_1z_2-2z_1-3z_2+1)\in \mathbb{Q}[z_1,z_2]$.
    Its  remainder with respect to the GB of $\II$ is $R(\zz)=\frac{1}{9}(-z_1-2z_2)$, and $\mathcal{H}^{-1}(P(\zz))\subseteq \FFF_3(5/9, 4/9, 2/3)$. We have $\mu_P=\frac{7}{9}$ and $\mu_R=\frac{1}{3}$.
    The type-0 pmf of $P(\zz)$ is
   $\ff^P=(1/7,0,0,1/7,0,3/7,2/7,0)\in \FFF_3(4/7, 3/7, 5/7)$, and by Proposition \ref{cor:inverseMap} we have
\[\mathcal{H}^{-1}(P(\zz))=\left\{ f=\frac{7}{9}f^P+\frac{2}{9}g, \ g\in \BP\right\}.
\]
   We provide in Table \ref{tab:corr-range} the correlation ranges spanned by $f\in \mathcal{H}^{-1}(P(\zz))$, and their width.
\begin{table}[ht]
\centering
\renewcommand{\arraystretch}{1.8}
\begin{tabular}{@{}cccccc@{}}
\toprule
Pair & Range of $\rho^X_{ij}$ & $\Delta\rho^X_{ij}$ & Fr\'echet range & Fr\'echet width & Ratio \\
\midrule
$(1,2)$ & $\left[-\dfrac{11}{20},\,-\dfrac{1}{10}\right]$ & $\dfrac{9}{20}$
        & $\left[-1,\,\dfrac{4}{5}\right]$ & $\dfrac{9}{5}$ & $\dfrac{1}{4}$ \\
$(1,3)$ & $\left[-\dfrac{1}{2\sqrt{10}},\,\dfrac{1}{\sqrt{10}}\right]$ & $\dfrac{3}{2\sqrt{10}}$
        & $\left[-\dfrac{2}{\sqrt{10}},\,\dfrac{5}{2\sqrt{10}}\right]$ & $\dfrac{9}{2\sqrt{10}}$ & $\dfrac{1}{3}$ \\
$(2,3)$ & $\left[-\dfrac{1}{\sqrt{10}},\,\dfrac{1}{2\sqrt{10}}\right]$ & $\dfrac{3}{2\sqrt{10}}$
        & $\left[-\dfrac{5}{2\sqrt{10}},\,\dfrac{2}{\sqrt{10}}\right]$ & $\dfrac{9}{2\sqrt{10}}$ & $\dfrac{1}{3}$ \\
\bottomrule
\end{tabular}
\caption{Correlation ranges of $\mathcal{H}^{-1}(P(\zz))$ and their widths, compared with the Fr\'echet bounds of $\FFF_3(5/9,4/9,2/3)$; the last column reports the ratio of the widths.}
\label{tab:corr-range}
\end{table}
As an example, we take a pmf $\tilde{f}\in \mathcal{H}^{-1}(P(\zz))$ and find its correlation matrix.

   Let  $\tilde{f}=(1/9, 1/9, 0, 1/9, 0, 3/9, 3/9, 0)\in \mathcal{H}^{-1}(P(\zz))$. We have
   \[\tilde{f}=\frac{7}{9}f^P+\frac{2}{9}g,\]
   where $g=(0, 1/2,0,0,0,0,1/2,0) \in \BP$. Its correlation matrix $\tilde{\rho}$ is
 \[
\tilde{\rho}=
\begin{pmatrix}
1 & -0.550 & -0.158\\
-0.550 & 1 & 0.158\\
-0.158 & 0.158 & 1
\end{pmatrix}.
\]
Consider now the type-0 pmf of the remainder,
$f^R=(0,0,0,0,0,2/3,1/3,0)$. Since $\mu_R=1/3$,
any $f\in \mathcal{H}^{-1}(R(\zz))$ has the form
\[f=\frac{1}{3}f^R+\frac{2}{3}g, \qquad g\in \BP.\]
 The correlation ranges spanned by $f\in \mathcal{H}^{-1}(R(\zz))$ are reported in Table \ref{tab:corr-range-fR}.
\begin{table}[h!]
\centering
\renewcommand{\arraystretch}{1.8}
\begin{tabular}{@{}cccccc@{}}
\toprule
Pair & Range of $\rho^X_{ij}$ & $\Delta\rho^X_{ij}$ & Fr\'echet range & Fr\'echet width & Ratio \\
\midrule
$(1,2)$ & $\left[-1,\,\dfrac{7}{20}\right]$ & $\dfrac{27}{20}$
        & $\left[-1,\,\dfrac{4}{5}\right]$ & $\dfrac{9}{5}$ & $\dfrac{3}{4}$ \\
$(1,3)$ & $\left[-\dfrac{2}{\sqrt{10}},\,\dfrac{5}{2\sqrt{10}}\right]$ & $\dfrac{9}{2\sqrt{10}}$
        & $\left[-\dfrac{2}{\sqrt{10}},\,\dfrac{5}{2\sqrt{10}}\right]$ & $\dfrac{9}{2\sqrt{10}}$ & $1$ \\
$(2,3)$ & $\left[-\dfrac{5}{2\sqrt{10}},\,\dfrac{2}{\sqrt{10}}\right]$ & $\dfrac{9}{2\sqrt{10}}$
        & $\left[-\dfrac{5}{2\sqrt{10}},\,\dfrac{2}{\sqrt{10}}\right]$ & $\dfrac{9}{2\sqrt{10}}$ & $1$ \\
\bottomrule
\end{tabular}
\caption{Correlation ranges of $f=\frac{1}{3}f^R+\frac{2}{3}g$, with $f^R=\left(0,0,0,0,0,\frac{2}{3},\frac{1}{3},0\right)$, as $g$ varies over palindromic pmfs, compared with the Fr\'echet bounds for the margins $\pp=\left(\frac{5}{9},\frac{4}{9},\frac{2}{3}\right)$.}
\label{tab:corr-range-fR}
\end{table}

We now consider the upper Fr\'echet bound of the class $\FFF_3(5/9,4/9,2/3)$, \[
r_\star=\left(\frac{1}{3},\,0,\,0,\,0,\,\frac{1}{9},\,\frac{1}{9},\,0,\,\frac{4}{9}\right).
\]
Its correlation matrix is
\[
\rho^{\star} =
\begin{pmatrix}
1 & 0.8000 & 0.7906 \\
0.8000 & 1 & 0.6325 \\
0.7906 & 0.6325 & 1
\end{pmatrix}.
\]
Notice that
the correlation ranges of the whole Fr\'echet class $\FFF_3(\pp)=\mathcal{H}_{\II}^{-1}(R(\zz))$ are given by
\[
\rho_{12}\in[-1,\;0.8],\qquad
\rho_{13}\in[-0.6325,\;0.7906],\qquad
\rho_{23}\in[-0.7906,\;0.6325],
\]
and obviously the upper bounds coincide with the upper bounds of correlations in $ \mathcal{H}^{-1}(P_{\star}(\zz))$, since $r_\star\in\mathcal{H}^{-1}(P_\star(\zz))$.

We conclude this example by considering the Fr\'echet class $\FFF_3( 4/9,5/9, 2/3)$, with the same means, but ordered. In this case the upper Fr\'echet bound is
\[
\tilde{r}_{\star}=\left(
\frac13,0,0,0,\frac19,0,\frac19, \frac49
\right),
\]
and its polynomial is $\tilde{P}_{\star}(\zz)=\frac{1}{9}(-1-z_1-z_1z_2)$, expressed in the staircase simplex. Its correlation matrix is
\[
\tilde{\rho}^{\star}=
\begin{pmatrix}
1 & 0.80000 & 0.63246\\
0.80000 & 1 & 0.79057\\
0.63246 & 0.79057 & 1
\end{pmatrix},
\]
whose entries are a permutation of those of $\rho^{\star}$.
We have $\tilde{\mu}_{\star}=\frac{1}{3}$, and
any $f\in \mathcal{H}^{-1}(\tilde{P}_{\star}(\zz))$ has the form
\[f=\frac{1}{3}\tilde{f}_{\star}+\frac{2}{3}g, \qquad g\in \BP,\]
where $\tilde{f}_{\star}=(0,0,0,0,1/3,0,1/3,1/3)$. The correlation ranges spanned in $\mathcal{H}^{-1}(\tilde{P}_{\star})$ and their widths are reported in Table \ref{tab:corr-range-fstar2}.
\begin{table}[ht]
\centering
\renewcommand{\arraystretch}{1.8}
\begin{tabular}{@{}cccccc@{}}
\toprule
Pair & Range of $\rho^{\star}_{ij}$ & $\Delta\rho^{\star}_{ij}$ & Fr\'echet range & Fr\'echet width & Ratio \\
\midrule
$(1,2)$ & $\left[-\dfrac{11}{20},\,\dfrac{4}{5}\right]$ & $\dfrac{27}{20}$
        & $\left[-1,\,\dfrac{4}{5}\right]$ & $\dfrac{9}{5}$ & $\dfrac{3}{4}$ \\
$(1,3)$ & $\left[-\dfrac{5}{2\sqrt{10}},\,\dfrac{2}{\sqrt{10}}\right]$ & $\dfrac{9}{2\sqrt{10}}$
        & $\left[-\dfrac{5}{2\sqrt{10}},\,\dfrac{2}{\sqrt{10}}\right]$ & $\dfrac{9}{2\sqrt{10}}$ & $1$ \\
$(2,3)$ & $\left[-\dfrac{2}{\sqrt{10}},\,\dfrac{5}{2\sqrt{10}}\right]$ & $\dfrac{9}{2\sqrt{10}}$
        & $\left[-\dfrac{2}{\sqrt{10}},\,\dfrac{5}{2\sqrt{10}}\right]$ & $\dfrac{9}{2\sqrt{10}}$ & $1$ \\
\bottomrule
\end{tabular}
\caption{Correlation ranges of $\mathcal{H}^{-1}(\tilde{P}_\star(\zz))$, compared with the Fr\'echet bounds for the margins $\FFF_3\left(\frac{4}{9},\frac{5}{9},\frac{2}{3}\right)$.}
\label{tab:corr-range-fstar2}
\end{table}
\end{example}

Theorem 1 in \cite{huber2019admissible}
asserts that for any $s\in \mathcal{S}$ there is $g\in \BP$ such that they have the same correlation matrix. This means that we can completely characterize the correlation structure of all the pmfs $f=\mu_Pf^P+(1-\mu_{P})s\in \FFF_d(\pp)$, $s\in \mathcal{S}$, through the correlation structure of $\mathcal{H}^{-1}(P(\zz)).$ In \cite{huber2019admissible} the correlation structure of $\BP$ has been characterized in terms of the cut polytope $\mathrm{CUT}_d$.
We recall the definitions for this  polytope.
Given a subset $S$ of the vertex set $V_n=\{1,\ldots,n\}$, let
$\delta(S)$ denote the vector of $\mathbb{R}^{\binom{n}{2}}$
defined by
\begin{equation}
\delta(S)_{ij} =
\begin{cases}
1 & \text{if } |S\cap\{i,j\}|=1,\\
0 & \text{otherwise},
\end{cases}
\label{eq:cut_semimetric}
\end{equation}
for $1\leq i<j\leq n$.
We call $\delta(S)$ the cut vector.
The polytope in $\mathbb{R}^{\binom{n}{2}}$ defined
as the convex hull of the cut vectors $\delta(S)$,
$S\subseteq V_n$, is called the \textit{cut polytope} and is
denoted by $\mathrm{CUT}_n$. Hence,
\begin{equation}
\mathrm{CUT}_n=
\left\{
\sum_{S\subseteq V_n}\lambda_S\delta(S)
\;\middle|\;
\sum_{S\subseteq V_n}\lambda_S=1
\text{ and }
\lambda_S\geq 0
\text{ for all } S\subseteq V_n
\right\}.
\label{eq:cut_polytope}
\end{equation}
Theorem 2 in \cite{huber2019admissible} proves  that a vector of correlations $\boldsymbol{\rho}=(\rho_{ij})_{i<j}$ is an admissible correlation vector for a $d$-dimensional symmetric Bernoulli random vector if and only if $\frac{\boldsymbol{1}-\boldsymbol{\rho}}{2}\in \text{CUT}_d$.
By \eqref{eq:sigma}, if $\XX$ has pmf $f\in \mathcal{H}^{-1}(P(\zz))$, $\Sigma_{\XX}$ is an affine transformation of $\Sigma_G$, where  $\GG$ has pmf $g\in \BP$;  therefore,  $\mathcal{H}^{-1}(P(\zz))$ inherits the correlation structure of $\BP$.  Indeed, let  $\boldsymbol{\gamma}=(\gamma_{ij})_{i<j}$, where\[\gamma_{ij}=\frac{
\mu_P\rho_{ij}^{X^P}{\sigma_i^{X^P}\sigma_j^{X^P}}
+\mu_P(1-\mu_P)(y_i-1/2)(y_j-1/2)
}
{{\sigma_i^X\sigma_j^X}}\]
is the vector of constant terms in \eqref{eq:corr}. Then the set of correlation vectors of the pmfs in $\mathcal{H}^{-1}(P(\zz))$ is
\[
\left\{\boldsymbol{\gamma}+\tfrac12\Lambda-\Lambda\circ\boldsymbol{\delta}:\ \boldsymbol{\delta}\in\mathrm{CUT}_d\right\},
\]
where $\Lambda=\big(\frac{1-\mu_P}{2{\sigma^X_i\sigma^X_j}}\big)_{i<j}$ and $\circ$ denotes the componentwise (Hadamard) product.
\begin{Acknowledgments}
The research ideas, results and proofs in this paper were developed entirely by the authors. Claude (Anthropic, model Claude Opus 5.5) was used only as a support tool, to check the mathematical derivations and to revise the English of the manuscript. All suggestions were reviewed by the authors, who take full responsibility for the content of the paper.
\end{Acknowledgments}

\bibliographystyle{amsplain}
\bibliography{biblio}
\end{document}